\documentclass[reqno,12pt]{amsart}
\usepackage{amsmath, amssymb, amsthm, amsfonts, mathtools} 
\usepackage[english]{babel}
\usepackage{bbm}
\usepackage{graphicx}
\usepackage{url}
\usepackage{soul}
\usepackage{epstopdf}
\usepackage[ruled,vlined]{algorithm2e}
\usepackage[a4paper,bindingoffset=0.5cm,left=2cm,right=2cm,top=2.5cm,bottom=2cm,footskip=.8cm]{geometry}
\usepackage{rotating}
\usepackage{amsbsy,enumerate}
\usepackage{comment}
\usepackage{mathrsfs} 
\usepackage{enumitem}
\usepackage{cancel}
\usepackage{subcaption}
\usepackage{mathrsfs}
\usepackage{float}
\usepackage{xcolor} 
\usepackage{dashrule} 
\usepackage{caption}

\newcommand{\bs}{\boldsymbol}

\newcommand{\vb}{\vspace{3.2mm}}
\renewcommand{\hat}{\widehat}

\newcommand{\vertiii}[1]{{\left\vert\kern-0.25ex\left\vert\kern-0.25ex\left\vert #1 \right\vert\kern-0.25ex\right\vert\kern-0.25ex\right\vert}}
\allowdisplaybreaks
\usepackage{hyperref}

\allowdisplaybreaks

\newtheorem{lemma}{Lemma}
\newtheorem{corollary}{Corollary}

\newtheorem{theorem}{Theorem}
\newtheorem{remark}{Remark}
\newtheorem{example}{Example}

\newtheorem{proposition}{Proposition}

\usepackage[utf8]{inputenc}
\usepackage{type1cm}         
\usepackage{multicol}        
\usepackage[bottom]{footmisc}

\DeclareMathAlphabet{\mathcal}{OMS}{cmsy}{m}{n}

\usepackage{newtxtext}       %
\usepackage{newtxmath}       

\usepackage{pgfplots}

\usepackage{tikz}
\usetikzlibrary{automata,positioning}
\usetikzlibrary{decorations.pathreplacing,decorations.markings,shapes.geometric}
\usetikzlibrary{shapes,arrows}
\usetikzlibrary{backgrounds,calc,positioning}

\usepackage{pgfplots}
\pgfplotsset{compat=1.9}

\usetikzlibrary{chains,shapes.multipart}
\usetikzlibrary{shapes,calc}
\usetikzlibrary{automata,positioning}

\usepackage{tikz}
\usetikzlibrary{automata,positioning}
\usetikzlibrary{decorations.pathreplacing,decorations.markings,shapes.geometric}
\usetikzlibrary{shapes,arrows}
\usetikzlibrary{backgrounds,calc,positioning}

\tikzset{
    lambda/.style={
        thick,
        shorten >=2pt,
        shorten <=2pt
    },
    reply/.style={
        thick,
        dashed,
        shorten >=2pt,
        shorten <=2pt
    }
}

\tikzset{
  every node/.style={
    circle,
    draw,
    fill=blue!30,
    minimum size=6mm
  }
}
\begin{document}

	\title[Inference of Jackson networks from end-to-end data]{Inference of Jackson networks from end-to-end data}
\author[P.W. Glynn  {\tiny and} M. Mandjes]{P.W. Glynn  {\tiny and} M. Mandjes}


\begin{abstract}
We study the identification and estimation of an open Jackson network
with single-server stations from passive end-to-end customer records.
For each customer, only its entry and exit nodes and its arrival and
departure times are observed; intermediate routes, service completions,
and queue lengths are not available. When every node receives external
arrivals, immediate departure is possible from every node, and
self-transitions are excluded, we obtain an explicit reconstruction of
the external arrival rates, routing probabilities, and service rates.
This yields a simple estimator based on the matched customer records,
for which we establish asymptotic normality.

\noindent
We then show that these conditions are sufficient but not necessary for
identifiability. The same end-to-end records reveal additional
information: the total population in the network can be reconstructed
from the arrival and departure times, and customers that arrive to an
empty network and leave before the next external arrival provide
particularly direct information about the routing and service
mechanisms. Using these isolated-customer observations, we derive a
rank condition for full identifiability when the direct reconstruction
fails. If every node receives external arrivals, this rank condition
holds for almost every vector of service rates for any fixed open
routing matrix without self-transitions, even with a single exit node.
We also give a graph-based sufficient condition for the rank condition
to hold at all admissible parameter values, and exhibit a tandem
network in which the service rates can be recovered only up to
permutation.

\vb


\vb

\noindent
{\sc Affiliations.} 
PG is with the Department of Management Science and Engineering, Stanford University, Stanford, CA 94305, United States.

\noindent 
MM is with Mathematical Institute, Leiden University, Leiden, 
The Netherlands; he is also affiliated with (a)~Korteweg-de Vries Institute for Mathematics, University of Amsterdam, Amsterdam, The Netherlands, (b)~E{\sc urandom}, Eindhoven University of Technology, Eindhoven, The Netherlands, (c)~Amsterdam Business School, Faculty of Economics and Business, University of Amsterdam, Amsterdam, The Netherlands.

\noindent Date: {\it \today}.

\vb

\noindent
{\sc Acknowledgments.} 
MM's research has been funded by the NWO Gravitation project {\tiny NETWORKS} under grant agreement no.\ 024.002.003.

\vb

\noindent
{\sc Email.} \url{glynn@stanford.edu}, \:\url{m.r.h.mandjes@math.leidenuniv.nl}

\end{abstract}

 \maketitle

\newpage
\section{Introduction}\label{sec:intro} 
Our work studies a {\it passive queueing-network tomography} problem:
we seek to infer the internal parameters of a queueing network from
records of customers entering and leaving the system. Specifically, we
investigate to what extent the parameters of an open {\it Jackson network}
with single-server stations \cite{Jackson1957} can be recovered from end-to-end customer
records alone. For each customer, we observe its entry and exit nodes
and its arrival and departure times, but not its intermediate route,
individual service completions, or the queue lengths encountered during
its passage through the network. The question is therefore both
structural and statistical: which network parameters are identifiable
from these observations, and how can they be estimated when
identifiability holds?

Network tomography has been studied extensively, with much of the
literature concerned with recovering internal network characteristics
from indirect or end-to-end measurements. A broad overview is provided
in \cite{Castro2004}, while \cite{Tsang2003} considers the recovery of
internal queueing-delay distributions from end-to-end packet
measurements. Questions of identifiability and statistical estimation
from indirect observations are studied, for example, in
\cite{Chen2010}, and \cite{Vardi1996} considers the estimation of
origin--destination traffic intensities from link-level measurements.
An extensive account of inverse problems in queueing theory,
with particular emphasis on active and passive measurements in
communication networks, is provided in \cite{Baccelli2009}.
Much of this literature uses deliberately generated probe traffic to
learn about the internal network.

Our setting differs in two important respects. First, the observations
are entirely {\it passive}: no additional traffic is generated for
statistical purposes, and inference is based only on customers that
would have entered the network anyway. Second, the records are {\it matched
at the customer level}: for each observed arrival, we know the departure
of that same customer, even though its route through the network is
unobserved. Thus neither the entry nor the exit node is chosen by the
statistician. As will become important below, some of these naturally
occurring customers provide particularly informative observations about
the internal routing and service mechanisms.

\medskip
Statistical inference for queueing systems has received considerable
attention; a comprehensive survey is provided in
\cite{Asanjarani2021}. Classical contributions to inference from
partial observations include the queue inference engine developed in
\cite{Larson1990,BertsimasServi1992}, where queueing characteristics
are inferred from service commencement and completion times.
Closer to our observation scheme, \cite{Park2011} investigates the
reconstruction of the internal operation of a queueing system from
customer arrival and departure times.
The use of queueing identities to construct indirect estimators of
system characteristics, and the associated statistical efficiency
issues, is explored in \cite{GlynnWhitt1989}.
In the broader context of statistical inference for continuous-time
Markov processes, \cite{DuffieGlynn2004} develops moment-based
estimators from observations collected at random sampling epochs.
Unlike in the basic observation scheme considered there, in our
setting the state of the underlying Markov process is not observed.

For queueing networks, we mention a few representative contributions.
The approach in \cite{Liu2006} estimates queueing-model parameters
using end-to-end response times together with aggregate measurements
of system throughput and server utilization, assuming known job
routes. Bayesian inference from incomplete request traces containing
information about internal queueing events is considered in
\cite{SuttonJordan2011}, while \cite{TsitsiashviliOsipova2009} studies
parameter estimation for product-form queueing networks using
observations of the stationary queue-length distribution.
Closely related to our observation scheme is
\cite{EdelmannWichelhaus2014}, which develops nonparametric estimators
of the service-time distributions in discrete-time infinite-server
queueing networks from external arrival and departure records alone.
Particularly relevant to our work is \cite{Kumar2025}, which exploits
end-to-end delays to estimate residual service capacities and recover
routing-tree topologies. A different observation scheme is considered
in \cite{Gupta2025}, where routing matrices, arrival rates, and
service-time parameters of infinite-server queueing networks are
estimated from population counts observed at discrete time points.
Our focus is on the simultaneous identification of the external
arrival rates, routing probabilities, and service rates of an open
single-server Jackson network, based solely on customer entry and exit
records, without observations of its internal operation.

A related but distinct literature studies the recovery of latent
interaction structures in high-dimensional point-process models.
For example, \cite{Cai2024} considers latent network estimation for
high-dimensional multivariate point processes using sparse methods.
Large interaction networks can also be represented through graphons;
graphon-based Hawkes processes and their statistical analysis are
studied in \cite{Baars2025Graphon,Xu2021}, while
\cite{Baars2026Graphon} develops procedures for recovering latent
network structures in such models. These works share our interest
in learning hidden network structure from indirect observations, but
consider different stochastic models and observation schemes.

\medskip

Our first contribution concerns a regime in which the network can be
reconstructed particularly simply from the matched customer records.
Under transparent conditions --- each node receives external arrivals,
every node has a positive probability of immediate departure, and
self-transitions are excluded --- the entry and exit nodes determine
the routing matrix explicitly. The external arrival rates follow from
the observed arrival process, while the service rates can be recovered
from conditional mean sojourn times. These relations lead to an
explicit estimator based on the full sample of customer records. We
prove its asymptotic normality by exploiting the regenerative structure
of the network.

The conditions used for the direct reconstruction are sufficient but
not necessary for identifiability. Our second contribution therefore
takes a different approach. Rather than insisting on a reconstruction
that treats all customer records in the same way, we exploit features
of the observations that are particularly informative about the hidden
network. Two such features play a central role. First, since the arrival
and departure times of every customer are observed, the {\it total population}
in the network can be reconstructed at any time. Second, one can
identify {\it isolated customers}: customers that arrive to an empty
network and leave before the next external arrival. During such a
passage there are no queueing interactions, so these customers reveal
the routing and service mechanisms in a particularly direct form.

This change of perspective allows substantially weaker conditions on
external arrivals and immediate departures. The isolated customers form
only a subset of the observed customers and may be relatively rare in a
heavily loaded network, but they remain informative in situations where
the direct reconstruction fails. We use these observations to construct
a sequence of matrices describing the single-customer dynamics before
departure. A rank condition on these matrices yields a sufficient
condition for full identifiability even when immediate departure is
impossible from some nodes. Importantly, for any fixed open routing
matrix without self-transitions, this rank condition is satisfied for
almost every vector of service rates. Thus, if every node receives
external arrivals, even a single node allowing immediate departure
suffices for {\it generic identifiability}. We also give a sufficient
condition on the routing graph that guarantees full identifiability
for every admissible choice of service rates and routing probabilities
when every node receives external arrivals.
By time reversal, there is a dual genericity result when every node
allows immediate departure but some nodes receive no external arrivals,
provided all node loads are positive.

This distinction also highlights a statistical trade-off. The
full-sample direct reconstruction is simple and uses all matched customer
records, but it relies on stronger structural assumptions. The
isolated-customer approach remains applicable under considerably weaker
assumptions, but uses only a selected subset of the observations and may
therefore result in less precise estimation. The latter construction is
again explicit and leads directly to estimators of the network
parameters.

We also examine the limits of identifiability. Distinct networks may
generate the same distribution of end-to-end records, and simple tandem
networks provide useful examples. In a two-node tandem without feedback,
the two service rates can be identified as an unordered pair, but their
assignment to the two nodes cannot be recovered. Introducing feedback routing from node~2 back to node~1 changes the
picture: the stationary distribution of the total population, together
with information from isolated customers, is sufficient to separate the
feedback probability from the service rates. These examples
illustrate both genuine nonidentifiability and the additional information
that can be extracted from particular features of the observations.
The stationary distribution of the total population is informative more
generally. When all node loads are positive, it identifies the number of
nodes as well as the unordered collection of their loads. This suggests
a natural model-order selection procedure when the number of nodes is
not known in advance.

A further insight is that customer-level matching is not needed for all
of our identification results. Suppose instead that arrivals and
departures are observed {\it separately}: for each arrival we know its time
and entry node, and for each departure we know its time and exit node,
but we do not know which departure corresponds to which arrival. The
total population in the network can still be reconstructed at every
time from the cumulative numbers of arrivals and departures. Moreover,
if a customer arrives when the network is empty and departs before the
next external arrival, then that departure can be matched to the arrival
without any additional information. Hence both the population process
and the isolated-customer observations remain available. As a result,
several of the identification arguments in the second part of the paper
continue to apply even when customer-level matching is unavailable.

Taken together, the results delineate what can and cannot be learned
about a Jackson network without observing its internal paths or queues.
Matched end-to-end records permit a particularly simple reconstruction
under suitable conditions. Beyond that regime, the population process
and naturally occurring isolated customers can support identification
even when some nodes receive no external arrivals or allow no immediate
departure, and in some cases even when arrivals and departures are not
matched customer by customer. Isolated customers may be relatively rare,
but under stability they occur with positive long-run frequency. In this
sense, they play a role similar to that of probe packets in classical
network tomography, while arising naturally from the queueing system.

\medskip

The remainder of the paper is organized as follows.
Section~\ref{sec:model} introduces the Jackson network, the observation
scheme, and the statistical objective. Section~\ref{esti} develops the
explicit full-sample reconstruction and estimator under the basic
identifiability conditions, and Section~\ref{sec:clt} establishes its
asymptotic normality. Section~\ref{sec:beyond} investigates
identifiability beyond these conditions, using the total population
process and isolated-customer observations, and also considers unknown
network dimension and unmatched arrival and departure records.
Section~\ref{sec:numerics} presents numerical illustrations of the main
mechanisms, and Section~\ref{sec:conclusion} concludes.

\section{Model and objectives}\label{sec:model}

In this section we describe the model and observation scheme, and formulate our statistical objective.

\subsection{Model} We consider a single-server Jackson network consisting of $d\in\mathbb{N}$ interconnected nodes. External arrivals to node $i$ form a Poisson process with rate $\lambda_i$, and service times at node $i$ are exponentially distributed with rate $\mu_i$. At each node, customers are served in order of arrival. The external arrival processes and service times are mutually independent. Upon completing service at node $i$, a customer moves to node $j\in\{1,\ldots,d\}$ with probability $p_{ij}$, or leaves the network with probability $p_{i0}$. These routing decisions are independent of all arrival and service processes.

We denote the vectors of external arrival rates and service rates by $\bs\lambda\in\mathbb{R}_+^d$ and $\bs\mu\in\mathbb{R}_+^d$, respectively. The routing probabilities satisfy $\smash{\sum_{j=0}^d p_{ij}=1}$ for every $i=1,\ldots,d$, with $p_{ij}\geqslant 0$. We write $\smash{P=(p_{ij})_{i,j=1}^d}$ for the substochastic matrix of routing probabilities between nodes. We assume that its spectral radius ${\rm r}(P)$ is strictly smaller than $1$, so that customers eventually leave the network and the traffic equations have a unique finite solution.

Let $\bs\gamma\in\mathbb{R}_+^d$ denote the vector of total arrival rates at the nodes, including both external arrivals and internally routed customers. It is the unique solution of the traffic equations $\bs\gamma=\bs\lambda+P^\top\bs\gamma$. The traffic intensity at node $i$ is $\rho_i:=\gamma_i/\mu_i$. We assume that the network is stable, meaning that $\rho_i<1$ for every
$i=1,\ldots,d$; vector inequalities below are understood componentwise.
Thus, throughout the paper we impose the following assumption:
\begin{equation}
\mbox{The parameters $(\bs\lambda,\bs\mu,P)$ satisfy ${\rm r}(P)<1$ and $\bs\rho<\bs 1$.}
\tag{A1}
\label{eq:ass1}
\end{equation}

Let $\bs X(t)\in\mathbb{N}_0^d$ denote the queue-length process, where $X_i(t)$ is the number of customers at node $i$ at time $t$, including any customer in service. Under \eqref{eq:ass1}, this process has a unique stationary distribution.
Writing $\bs X$ for a random vector with this distribution, the classical
Jackson product form gives
\begin{equation}
\mathbb{P}(\bs X=\bs m)
=\prod_{i=1}^d(1-\rho_i)\rho_i^{m_i},
\qquad \bs m\in\mathbb{N}_0^d;
\label{eq:product-form}
\end{equation}
see, for instance, \cite{Jackson1957}.

\subsection{Observation scheme and objective}
Unless stated otherwise, we assume that observation starts at time
zero with an empty network. We index customers in order of their arrival to the network. For
customer $n$, we observe the entry node $I_n\in\{1,\ldots,d\}$, the
exit node $J_n\in\{1,\ldots,d\}$, the arrival time
$A_n\in\mathbb{R}$, and the departure time $D_n\in\mathbb{R}$ of that
same customer. We do not observe its intermediate route or any of the
queue lengths or service completions it encounters. We collect the
observations for customer $n$ in the vector
$\bs Y_n:=(I_n,J_n,A_n,D_n)$.

Given the first $N$ observed customer records
$\bs Y_1,\ldots,\bs Y_N$, where $N$ denotes the sample size, our
objective is to recover the model parameters $(\bs\lambda,\bs\mu,P)$. We first show
how these parameters can be reconstructed from simple characteristics
of the observed records and use this to construct explicit estimators,
for which we subsequently establish asymptotic normality as
$N\to\infty$. We then investigate identifiability beyond the conditions
required for this direct reconstruction, including a weaker observation
scheme in which arrivals and departures cannot be matched customer by
customer.

\section{Estimator}\label{esti}

We now construct estimators of the external arrival rates $\bs\lambda$,
the routing matrix $P$, and the service rates $\bs\mu$ from the
end-to-end observations.

\subsection{Estimation of external arrival rates}

We impose the following assumption:
\begin{equation}
\mbox{All external arrival rates are strictly positive: $\bs\lambda>\bs 0$.}
\tag{A2}
\label{eq:ass2}
\end{equation}
Let $\Lambda:=\sum_{i=1}^d\lambda_i$. The superposition of the external
arrival processes is a Poisson process with rate $\Lambda$, and the
successive entry nodes are independent, with
$\mathbb P(I_n=i)=\lambda_i/\Lambda$. Setting $A_0:=0$, the interarrival
times $A_n-A_{n-1}$ are therefore independent and exponentially
distributed with rate $\Lambda$. Let
$\smash{M_{i,N}:=\sum_{n=1}^N\mathbf{1}\{I_n=i\}}$ denote the number of
customers entering the network at node $i$ among the first $N$
customers. A natural estimator of $\lambda_i$ is
$\smash{\hat\lambda_{i,N}:=M_{i,N}/A_N}$, for $i=1,\ldots,d$.
Summing over $i$, we obtain the estimator of the total external
arrival rate, $\smash{\widehat\Lambda_N:=N/A_N}$.

\subsection{Estimation of the routing matrix}

For $i,j=1,\ldots,d$, let
$q_{ij}:=\mathbb P(J_n=j\mid I_n=i)$ denote the probability that a customer entering at node $i$ eventually leaves the network from node $j$. Under \eqref{eq:ass2}, these conditional probabilities are well-defined. Write $Q:=(q_{ij})_{i,j=1}^d$ for the matrix of eventual exit probabilities and $D_0:=\operatorname{diag}\{p_{10},\ldots,p_{d0}\}$.

Conditioning on what happens after the first service completion at node $i$ yields
\begin{equation}
q_{ij}
=
p_{i0}\mathbf{1}\{i=j\}
+\sum_{k=1}^d p_{ik}q_{kj}.
\label{eq:exit}
\end{equation}
To recover $P$ from $Q$, we impose the following additional assumption:
\begin{equation}
\mbox{For every $i=1,\ldots,d$, we have $p_{ii}=0$ and $p_{i0}>0$.}
\tag{A3}
\label{eq:ass3}
\end{equation}

\begin{lemma}
Under \eqref{eq:ass3}, the matrix $Q$ is nonsingular, and the routing probabilities are uniquely determined by $Q$ through
\[
p_{i0}=\frac{1}{(Q^{-1})_{ii}},
\qquad
p_{ij}=-\frac{(Q^{-1})_{ij}}{(Q^{-1})_{ii}},
\quad j\neq i.
\]
\end{lemma}

\begin{proof}
Equation~\eqref{eq:exit} gives $Q=D_0+PQ$, and hence
$(I-P)Q=D_0$. Since ${\rm r}(P)<1$, the matrix $I-P$ is nonsingular,
while \eqref{eq:ass3} implies that $D_0$ is nonsingular. Consequently,
\[
Q^{-1}=D_0^{-1}(I-P).
\]
The $(i,j)$-th entry of this matrix is
$(Q^{-1})_{ij}=p_{i0}^{-1}(\delta_{ij}-p_{ij})$, where $\delta_{ij}$
denotes the Kronecker delta. Since $p_{ii}=0$, it follows that
\[
(Q^{-1})_{ii}=\frac{1}{p_{i0}},
\qquad
(Q^{-1})_{ij}=-\frac{p_{ij}}{p_{i0}},
\quad j\neq i.
\]
Rearranging gives the stated formulas.
\end{proof}

\begin{remark}\label{R1}{\em
The two conditions in \eqref{eq:ass3} play different roles. Given
${\rm r}(P)<1$ in \eqref{eq:ass1}, the identity
$Q=(I-P)^{-1}D_0$ shows that the condition $p_{i0}>0$ for every $i$
is precisely what guarantees that $Q$ is nonsingular.

The condition $p_{ii}=0$ is instead needed to recover the original
routing probabilities from the $(I_n,J_n)$ records. Indeed, if
$p_{ii}>0$, then these records identify only the effective routing
probabilities
\begin{equation}
r_{i0}:=\frac{p_{i0}}{1-p_{ii}},
\qquad
r_{ij}:=\frac{p_{ij}}{1-p_{ii}},\quad j\neq i,
\qquad
r_{ii}:=0.
\label{eq:effective-routing}
\end{equation}
Thus $p_{ii}$ and the original routing probabilities cannot be
recovered separately from the $(I_n,J_n)$ records alone. Moreover,
the conditional mean sojourn times used below identify the
corresponding effective service rate $(1-p_{ii})\mu_i$, rather than
$\mu_i$ and $p_{ii}$ separately. Hence, without the
assumption $p_{ii}=0$, the direct reconstruction identifies the
effective no-self-transition parameters, but not the original
parameters themselves.

We do not claim that self-transition probabilities are unidentifiable
from the full matched end-to-end records $\bs Y_n=(I_n,J_n,A_n,D_n)$.
The direct reconstruction uses only the entry-to-exit probabilities
and the conditional mean sojourn times, whereas the full records
contain additional distributional information that could in principle
be informative about self-transitions.
}
\hfill$\Diamond$
\end{remark}

\begin{remark}\label{rem:time-reversal} \em
There is a useful time-reversal interpretation of
\eqref{eq:ass2}--\eqref{eq:ass3}. In stationarity, the time reversal of
the Jackson network is again a Jackson network, with the same service
rates and parameters
\begin{equation}
\lambda_i^{\leftarrow}:=\gamma_i p_{i0},
\qquad
p_{ij}^{\leftarrow}:=\frac{\gamma_jp_{ji}}{\gamma_i},
\qquad
p_{i0}^{\leftarrow}:=\frac{\lambda_i}{\gamma_i}.
\label{eq:time-reversal}
\end{equation}
Hence the condition $\lambda_i>0$ in the forward network corresponds
to $p_{i0}^{\leftarrow}>0$ in the reversed network, while
$p_{i0}>0$ corresponds to $\lambda_i^{\leftarrow}>0$; moreover,
$p_{ii}=0$ is preserved under time reversal. Thus the requirements
$\lambda_i>0$ and $p_{i0}>0$ are dual under time reversal: reversing
time exchanges the two rather than removing either of them.

This symmetry is also reflected in the observation scheme. A matched
record $(I_n,J_n,A_n,D_n)$ becomes, after reversing time, a matched
record with entry node $J_n$, exit node $I_n$, arrival time $-D_n$,
and departure time $-A_n$. Thus the basic reconstruction can equally
be viewed in the reversed network whenever the corresponding positivity
conditions hold.
\hfill$\Diamond$
\end{remark}

The entries of $Q$ can be estimated directly from the observed entry
and exit nodes. Let
$M_{ij,N}:=\sum_{n=1}^N\mathbf{1}\{I_n=i,J_n=j\}$ denote the number
of customers entering the network at node $i$ and leaving it from node
$j$ among the first $N$ customers. For $i,j=1,\ldots,d$, define
$\widehat q_{ij,N}:=M_{ij,N}/M_{i,N}$ whenever $M_{i,N}>0$. Since the
external arrivals and routing decisions are independent across
customers, the pairs $(I_n,J_n)$ are independent and identically
distributed, with
$\mathbb P(I_n=i,J_n=j)=\lambda_iq_{ij}/\Lambda$. The strong law of
large numbers gives, as $N\to\infty$,
\[
\frac{M_{i,N}}{N}\xrightarrow{\mathrm{a.s.}}
\frac{\lambda_i}{\Lambda}>0,
\qquad
\frac{M_{ij,N}}{N}\xrightarrow{\mathrm{a.s.}}
\frac{\lambda_iq_{ij}}{\Lambda}.
\]
Hence $M_{i,N}>0$ eventually almost surely, and
$\widehat q_{ij,N}\to q_{ij}$ almost surely. Let
$\smash{\widehat Q_N:=(\widehat q_{ij,N})_{i,j=1}^d}$. Then
$\widehat Q_N\to Q$ almost surely, so that, by the nonsingularity of
$Q$, also $\smash{\widehat Q_N}$ is nonsingular eventually almost
surely. Moreover,
$(\widehat Q_N^{-1})_{ii}\to 1/p_{i0}>0$ almost surely. We may
therefore define
\[
\hat p_{i0,N}
:=\frac{1}{(\widehat Q_N^{-1})_{ii}},
\qquad
\hat p_{ij,N}
:=-\frac{(\widehat Q_N^{-1})_{ij}}
{(\widehat Q_N^{-1})_{ii}},
\quad j\neq i,
\qquad
\hat p_{ii,N}:=0.
\]
These estimators are strongly consistent. For finite $N$, some of the
estimated routing probabilities may be negative, particularly when the
corresponding true probabilities are zero. If a feasible routing matrix
is required, the estimated matrix can be projected onto the set of
admissible routing matrices.

\subsection{Estimation of service rates}

Let $\tau_i$ denote the stationary mean sojourn time of a customer
entering the network at node $i$. We estimate $\tau_i$ by
\[
\hat\tau_{i,N}
:=
\frac{1}{M_{i,N}}
\sum_{n=1}^N(D_n-A_n)\mathbf{1}\{I_n=i\}.
\]
Let $\delta_i:=1/(\mu_i-\gamma_i)$ denote the mean duration of a visit
to node $i$ in stationarity. As pointed out in \cite[\S3]{Lemoine1987},
the vector $\bs\tau$ satisfies $\bs\tau=\bs\delta+P\bs\tau$, or
equivalently $\bs\delta=(I-P)\bs\tau$. Since
$\bs\gamma=(I-P^\top)^{-1}\bs\lambda$, it follows that
\[
\mu_i
=
\big((I-P^\top)^{-1}\bs\lambda\big)_i
+
\big[((I-P)\bs\tau)_i\big]^{-1}.
\]

Collect the estimators defined above in the matrix and vectors
\[
\widehat P_N:=(\hat p_{ij,N})_{i,j=1}^d,
\qquad
\widehat{\bs\lambda}_N:=(\hat\lambda_{1,N},\ldots,\hat\lambda_{d,N})^\top,
\qquad
\widehat{\bs\tau}_N:=(\hat\tau_{1,N},\ldots,\hat\tau_{d,N})^\top.
\]
We then estimate the service rates by
\[
\hat\mu_{i,N}
:=
\hat\gamma_{i,N}
+
\big[((I-\widehat P_N)\widehat{\bs\tau}_N)_i\big]^{-1},
\qquad i=1,\ldots,d,
\]
where $\widehat{\bs\gamma}_N:=(I-\widehat P_N^\top)^{-1}
\widehat{\bs\lambda}_N$ is the estimator of the vector of total
arrival rates.

The identity $\bs\tau=\bs\delta+P\bs\tau$ itself does not require
$p_{ii}=0$. As discussed in Remark~\ref{R1}, this assumption is needed
for the direct reconstruction because the service-rate formula requires
the original routing matrix $P$, whereas the $(I_n,J_n)$ records
identify only the effective routing probabilities in
\eqref{eq:effective-routing} when self-transitions are allowed. The
mean-sojourn-time equations do not provide enough additional
information to determine both $\mu_i$ and $p_{ii}$ separately.
 
\begin{remark}\em
Interestingly, the stability requirement $\bs\rho<\bs 1$ in
\eqref{eq:ass1} is {\it not} needed for the reconstruction of the
external arrival rates and routing matrix. Indeed, the estimators of
$\bs\lambda$ and $Q$, and hence of $P$ under
\eqref{eq:ass2}--\eqref{eq:ass3}, depend only on the external
arrivals and the entry and exit nodes of the customers. We do not
develop the unstable case formally, but the following argument suggests
that the service rates remain identifiable and that one can also
determine which nodes are stable.

Following~\cite{GoodmanMassey1984}, let
$x_i:=\min\{\alpha_i,\mu_i\}$ denote the long-run throughput of node $i$,
where $\bs\alpha=\bs\lambda+P^\top\bs x$.
Let $\eta_i$ denote the long-run rate at which customers leave the
network from node $i$. This quantity is directly determined by the
departure records and satisfies $\eta_i=p_{i0}x_i$.
Hence $x_i=\eta_i/p_{i0}$, so that both $\bs x$ and $\bs\alpha$
are identified.

If $\alpha_i>x_i$, then node $i$ is strictly unstable and
$x_i=\mu_i$, so that its service rate is already identified.
In particular, if all nodes are strictly unstable, the departure
rates suffice to recover all service rates. For the remaining nodes,
i.e., those for which $\alpha_i=x_i$, we need to distinguish between
stable and critical nodes and, in the former case, determine the
difference between $\mu_i$ and $\alpha_i$.
The additional information needed is contained in very short
sojourn times. Informally, define
\[
c_i
:=
\lim_{h\downarrow0}\frac{1}{h}
\lim_{n\to\infty}
\mathbb P\big(
D_n-A_n\leqslant h,\ J_n=i
\,\big|\,
I_n=i
\big).
\]
If node $i$ is stable, its limiting probability of being empty is
$1-\alpha_i/\mu_i$; see~\cite{GoodmanMassey1984}. A short-sojourn
argument therefore gives $c_i=p_{i0}(\mu_i-\alpha_i)$, whereas
$c_i=0$ when $\alpha_i\geqslant\mu_i$. Combining this observation
with the expression for $x_i$, we obtain, irrespective of whether
node $i$ is stable,
\[
\mu_i=\frac{\eta_i+c_i}{p_{i0}}.
\]
The argument also identifies the stability status of each individual
node: stable nodes are characterized by $c_i>0$, strictly unstable
nodes by $\alpha_i>x_i$, and critical nodes by
$c_i=0$ and $\alpha_i=x_i$.
When the entire network is stable, the above identification formula
agrees with that derived earlier in this subsection, since
$\eta_i/p_{i0}=\gamma_i$ and
$c_i/p_{i0}=\mu_i-\gamma_i=[((I-P)\bs\tau)_i]^{-1}$.

Making this identification argument fully rigorous and developing
the corresponding estimators would require, in particular, a precise
analysis of the local sojourn-time behavior near zero. We do not
pursue this extension here.
\hfill$\Diamond$
\end{remark}

\subsection{Full estimator}

We now collect the componentwise estimators above into a single
parameter estimator. Throughout the remainder of this section, we
maintain assumptions \eqref{eq:ass1}--\eqref{eq:ass3}. Under these
assumptions, the quantities required in the construction are well
defined eventually almost surely.

We collect all parameters in a vector $\bs\theta$ of length
$d_\theta:=d^2+2d$. Its first $d^2$ entries are the routing
probabilities $p_{ij}$, with $i=1,\ldots,d$ and $j=0,\ldots,d$,
$j\neq i$; the next $d$ entries are
$\lambda_1,\ldots,\lambda_d$, and the final $d$ entries are
$\mu_1,\ldots,\mu_d$. We denote the corresponding estimator by
$\widehat{\bs\theta}_N$.

\begin{proposition}\label{prop:estimator-welldefined}
Under \eqref{eq:ass1}--\eqref{eq:ass3},
$\widehat{\bs\theta}_N$ is well defined eventually almost surely.
\end{proposition}

\begin{proof}
Assumption \eqref{eq:ass2} implies that
$M_{i,N}>0$ eventually almost surely for every $i$. Moreover,
$\widehat Q_N\to Q$ almost surely. By \eqref{eq:ass1},
${\rm r}(P)<1$, so $I-P$ is nonsingular, and by
\eqref{eq:ass3} all $p_{i0}$ are strictly positive. Hence
$Q=(I-P)^{-1}D_0$ is nonsingular, and therefore
$\widehat Q_N$ is nonsingular eventually almost surely. It follows
that $\widehat P_N\to P$ almost surely.

Again by \eqref{eq:ass1}, the network is stable, and the
regenerative strong law gives
$\widehat{\bs\tau}_N\to\bs\tau$ almost surely; see, for instance,
\cite[Chapter VI]{Asmussen2003}. Since
${\rm r}(P)<1$, also $I-\widehat P_N^\top$ is nonsingular eventually
almost surely. Finally,
\[
((I-\widehat P_N)\widehat{\bs\tau}_N)_i
\longrightarrow
((I-P)\bs\tau)_i
=
\frac{1}{\mu_i-\gamma_i}>0,
\]
where the final inequality follows from stability. Thus all inverses
and denominators appearing in $\widehat{\bs\theta}_N$ are well defined
eventually almost surely.
\end{proof}

Define the $d_Z$-dimensional transformed observation
\[
\bs Z_n
:=
\left(
\big(\mathbf{1}\{I_n=i,J_n=j\}\big)_{i,j=1}^d,\,
A_n-A_{n-1},\,
\big((D_n-A_n)\mathbf{1}\{I_n=i\}\big)_{i=1}^d
\right),
\]
where $d_Z:=d^2+d+1$, and let
$\bar{\bs Z}_N:=N^{-1}\sum_{n=1}^N\bs Z_n$.
The construction above shows that there exists a function $\Psi$,
defined in a neighborhood of the probability limit of
$\bar{\bs Z}_N$, such that, eventually almost surely,
\[
\widehat{\bs\theta}_N=\Psi(\bar{\bs Z}_N).
\]
This representation will be used in the asymptotic analysis below.

\section{Asymptotic normality}\label{sec:clt}

Throughout this section, we maintain assumptions
\eqref{eq:ass1}--\eqref{eq:ass3}. By
Proposition~\ref{prop:estimator-welldefined},
$\widehat{\bs\theta}_N$ is well defined eventually almost surely.
The representation
$\widehat{\bs\theta}_N=\Psi(\bar{\bs Z}_N)$ reduces the asymptotic
analysis to establishing a central limit theorem for
$\bar{\bs Z}_N$. The main complication is that the observations
$\bs Z_n$ are not independent, since the sojourn times of different
customers are affected by the same queue-length process. We handle
this dependence by exploiting the regenerative structure of the
network. More specifically, we divide the observations into cycles
separated by arrivals that find the network empty. The contributions
from successive complete cycles are then independent and identically
distributed; see, for instance, \cite[Chapter VI]{Asmussen2003}.
Following the usual approach to limit theorems for regenerative
processes (see, e.g., \cite{GlynnWhitt1993}), we first establish the
moment bounds needed for a central limit theorem for these cycle
contributions and then show that the contribution from the final
incomplete cycle is asymptotically negligible.

\subsection{Regenerative representation}

Recall that $\Lambda:=\sum_{i=1}^d\lambda_i$. With $\tau_i$ denoting
the stationary mean sojourn time of a customer entering at node $i$,
define
\[
\bs m:=
\left(
\left(\frac{\lambda_i}{\Lambda}q_{ij}\right)_{i,j=1}^d,\,
\frac{1}{\Lambda},\,
\left(\frac{\lambda_i}{\Lambda}\tau_i\right)_{i=1}^d
\right).
\]
Thus, $\bs m$ contains the long-run mean contributions per external
arrival corresponding to the components of $\bs Z_n$. In particular,
$\bs\theta=\Psi(\bs m)$. Our first objective is to prove that
\[
\check{\bs Z}_N:=
\frac{1}{\sqrt N}
\left(\sum_{n=1}^N\bs Z_n-N\bs m\right)
\]
converges in distribution to a zero-mean multivariate normal random
vector as $N\to\infty$.

\medskip
\noindent
{\it Forward interarrival times.}
There is a minor technical issue in applying a regenerative argument
directly to $\bs Z_n$. Its interarrival-time component is the backward
interarrival time $A_n-A_{n-1}$, whereas a regenerative cycle defined
by arrivals that find the network empty is most naturally described
in terms of forward interarrival times. For the proof, we therefore
introduce
\[
\widetilde{\bs Z}_n:=
\left(
\big(\mathbf{1}\{I_n=i,J_n=j\}\big)_{i,j=1}^d,\,
A_{n+1}-A_n,\,
\big((D_n-A_n)\mathbf{1}\{I_n=i\}\big)_{i=1}^d
\right).
\]
The sums of $\bs Z_n$ and $\widetilde{\bs Z}_n$ differ only in their
interarrival-time component, and, recalling that $A_0:=0$,
\[
\sum_{n=1}^N
\big((A_{n+1}-A_n)-(A_n-A_{n-1})\big)
=(A_{N+1}-A_N)-(A_1-A_0).
\]
Both terms on the right-hand side are exponentially distributed with
rate $\Lambda$, and hence, as $N\to\infty$,
\[
\frac{1}{\sqrt N}
\sum_{n=1}^N(\widetilde{\bs Z}_n-\bs Z_n)
\xrightarrow{\mathbb P}\bs 0.
\]
It therefore suffices to establish the desired central limit theorem
with $\bs Z_n$ replaced by $\widetilde{\bs Z}_n$.

\medskip
\noindent
{\it Regenerative cycles.}
For ease of exposition, we assume that the network is empty at the
beginning of the observation interval, so that the first external
arrival finds an empty system. For any other finite initial population,
the contribution from the customers arriving before the first
regeneration epoch is asymptotically negligible, so the limiting
results remain unchanged. Set $R_0:=1$ and, for $k=1,2,\ldots$, define
\[
R_k:=
\inf\{n>R_{k-1}:\bs X(A_n-)=\bs 0\}.
\]
Thus, $R_k$ is the index of the $(k+1)$-st arrival that finds the
network empty. The $k$-th regenerative cycle consists of the
customers with indices $R_{k-1},\ldots,R_k-1$. Define its length,
measured in numbers of external arrivals, and its corresponding
reward by
\begin{equation}
L_k:=R_k-R_{k-1},
\qquad
\bs W_k:=
\sum_{n=R_{k-1}}^{R_k-1}\widetilde{\bs Z}_n.
\label{defW}
\end{equation}
Since the network is empty immediately before each arrival with index
$R_k$, the strong Markov property and the memoryless property of the
external arrival processes imply that the pairs
$(\bs W_k,L_k)$, $k\in\mathbb N$, are independent and identically
distributed.

Let $C_k:=A_{R_k}-A_{R_{k-1}}$ denote the duration of cycle $k$.
We use $(C,L)$ to denote a generic pair with the same distribution
as $(C_k,L_k)$.

To apply a central limit theorem to the cycle rewards, we first need
suitable moment bounds on the cycle duration and the number of
arrivals in a cycle.

\begin{proposition}\label{P1}
Both $C$ and $L$ have a finite fourth moment. In addition,
$\mathbb E[(LC)^2]<\infty$.
\end{proposition}

\begin{proof}
We first establish an exponential moment for the cycle duration.
Let $T_{\bs 0}$ denote the hitting time of the empty state.
By \cite[Theorem~7.5.4 and Eq.~(7.12)]{Fayolle1995}, the first
return time to the empty state of the uniformized chain of a
stable open Jackson network has a finite exponential moment.
Since under \eqref{eq:ass2} each state $\bs e_i$ can be reached
from the empty state in one step, the hitting time of the empty
state starting from $\bs e_i$ also has a finite exponential moment
in the uniformized chain. As the inter-event times of the
uniformizing Poisson process are independent and exponentially
distributed, it follows that there exists $\theta_0>0$ such that
\[
\max_{i=1,\ldots,d}
\mathbb E_{\bs e_i}
\big[e^{\theta_0T_{\bs 0}}\big]<\infty,
\]
where $\bs e_i$ denotes the state containing one customer at node
$i$ and no customers elsewhere.

At the beginning of a regenerative cycle, the arriving customer
enters node $i$ with probability $\lambda_i/\Lambda$. Starting from
$\bs e_i$, let $T$ be the time until the network next becomes empty,
and let $S$ be the time from that epoch until the next external
arrival. Then $C=T+S$. Moreover, $S$ is exponentially distributed
with rate $\Lambda$ and, by the strong Markov property, is independent
of the history up to the epoch at which the network becomes empty.
Consequently, for any sufficiently small
$\theta\in(0,\min\{\theta_0,\Lambda\})$,
\[
\mathbb E[e^{\theta C}]
=
\frac{\Lambda}{\Lambda-\theta}
\sum_{i=1}^d
\frac{\lambda_i}{\Lambda}
\mathbb E_{\bs e_i}[e^{\theta T_{\bs 0}}]
<\infty.
\]
In particular, $\mathbb E[C^4]<\infty$.

We next consider the number of external arrivals in a cycle. Let
$B(t)$ denote the number of external arrivals after the arrival that
starts the cycle and during the subsequent time interval of length
$t$. Then $B(t)$ is a Poisson process with rate $\Lambda$, and
$L\leqslant 1+B(C)$. No independence between $B(C)$ and $C$ is
needed. On the event $\{k\leqslant C<k+1\}$, we have
$L\leqslant 1+B(k+1)$, and hence, by the Cauchy--Schwarz inequality,
\[
\begin{aligned}
\mathbb E[L^4]
&\leqslant
\sum_{k=0}^{\infty}
\mathbb E\left[
(1+B(k+1))^4
\mathbf{1}\{k\leqslant C<k+1\}
\right]
\\
&\leqslant
\sum_{k=0}^{\infty}
\big(\mathbb E[(1+B(k+1))^8]\big)^{1/2}
\mathbb P(C\geqslant k)^{1/2}.
\end{aligned}
\]
Since $B(k+1)$ is Poisson distributed with parameter
$\Lambda(k+1)$, there is a constant $c<\infty$ such that
$\mathbb E[(1+B(k+1))^8]\leqslant c(k+1)^8$. Moreover, the
exponential moment of $C$ gives
$\mathbb P(C\geqslant k)\leqslant
\mathbb E[e^{\theta C}]e^{-\theta k}$. It follows that
\[
\mathbb E[L^4]
\leqslant
c^{1/2}\mathbb E[e^{\theta C}]^{1/2}
\sum_{k=0}^{\infty}(k+1)^4e^{-\theta k/2}
<\infty.
\]
Another application of the Cauchy--Schwarz inequality gives
$\mathbb E[(LC)^2]\leqslant
(\mathbb E[L^4])^{1/2}(\mathbb E[C^4])^{1/2}<\infty$.
\end{proof}

\subsection{Central limit theorem for transformed observations}

\medskip
\noindent
{\it Number of regenerative cycles.}
We first determine the asymptotic number of regenerative cycles. By
\eqref{eq:product-form}, the stationary probability that the
network is empty is $\pi_0:=\prod_{i=1}^d(1-\rho_i)>0$. By {\sc Pasta}
\cite{Wolff1982} and the ergodic theorem, the fraction of external
arrivals that find the network empty converges almost surely to
$\pi_0$. Hence, defining
$V_N:=\max\{k\geqslant 0:R_k\leqslant N\}$, we have, as
$N\to\infty$,
\begin{equation}
\frac{V_N}{N}\xrightarrow{\mathrm{a.s.}}\pi_0.
\label{vas}
\end{equation}
On the other hand, the renewal strong law gives
$V_N/N\to1/\mathbb E[L_1]$ almost surely as $N\to\infty$.
Consequently, $\mathbb E[L_1]=1/\pi_0$.

The renewal-reward theorem
\cite[Chapter VI]{Asmussen2003} furthermore gives
\begin{equation}
\mathbb E[\bs W_1]
=
\mathbb E[L_1]\,\bs m.
\label{renrw}
\end{equation}
To see the meaning of this identity, consider, for example, the
components corresponding to the entry and exit nodes. An external
arrival enters at node $i$ with probability $\lambda_i/\Lambda$ and,
conditional on this event, eventually exits at node $j$ with
probability $q_{ij}$. Likewise, the long-run mean contribution of
the sojourn-time component corresponding to node $i$ is
$(\lambda_i/\Lambda)\tau_i$.

\medskip
\noindent
{\it Contribution from the complete cycles.}
Define the centered cycle rewards
$\bs U_k:=\bs W_k-L_k\bs m$. By \eqref{renrw}, the random vectors
$\bs U_k$ are independent and identically distributed with mean
zero. We next verify that they have finite second moments. For each
cycle,
\[
\sum_{n=R_{k-1}}^{R_k-1}
\mathbf{1}\{I_n=i,J_n=j\}\leqslant L_k,
\qquad
\sum_{n=R_{k-1}}^{R_k-1}(A_{n+1}-A_n)=C_k,
\]
while
\[
\sum_{n=R_{k-1}}^{R_k-1}
(D_n-A_n)\mathbf{1}\{I_n=i\}
\leqslant L_kC_k.
\]
Proposition~\ref{P1} therefore implies
$\mathbb E[\|\bs W_k\|^2]<\infty$ and
$\mathbb E[L_k^2]<\infty$, where $\|\cdot\|$ denotes the Euclidean
norm, and hence $\mathbb E[\|\bs U_k\|^2]<\infty$. Let
$\Sigma_U:=\operatorname{Cov}(\bs U_1)$ and define
$\Sigma:=\pi_0\Sigma_U$.

We can now establish the limiting distribution of the contribution
from the complete cycles. Recalling \eqref{vas}, fix
$\bs a\in\mathbb R^{d_Z}$. The random variables
$\bs a^\top\bs U_k$ are independent and identically distributed,
with mean zero and finite variance
$\bs a^\top\Sigma_U\bs a$. Anscombe's theorem
\cite{Anscombe1952} therefore yields, as $N\to\infty$,
\[
\frac{1}{\sqrt N}
\sum_{k=1}^{V_N}\bs a^\top\bs U_k
\xrightarrow{\mathrm d}
\mathcal N(0,\pi_0\,\bs a^\top\Sigma_U\bs a).
\]
Since this holds for every $\bs a\in\mathbb R^{d_Z}$, the
Cram\'er--Wold device \cite[p.~16]{vdV1998} gives, as
$N\to\infty$,
\begin{equation}
\frac{1}{\sqrt N}
\sum_{k=1}^{V_N}\bs U_k
\xrightarrow{\mathrm d}
\mathcal N(\bs 0,\Sigma).
\label{completecycles}
\end{equation}

\medskip
\noindent
{\it Contribution from the incomplete cycle.}
It remains to show that the contribution from the final, possibly
incomplete, cycle is asymptotically negligible. By the definitions
above,
\[
\sum_{n=1}^N\widetilde{\bs Z}_n-N\bs m
=
\sum_{k=1}^{V_N}\bs U_k
+
\left(
\sum_{n=R_{V_N}}^N\widetilde{\bs Z}_n
-(N-R_{V_N}+1)\bs m
\right).
\]
For $k\in\mathbb N$, let
$\smash{G_k:=\sum_{n=R_{k-1}}^{R_k-1}\|\widetilde{\bs Z}_n\|}$.
The bounds used above show that $G_k$ is bounded by a constant
multiple of $L_k+C_k+L_kC_k$, so Proposition \ref{P1} gives
$\mathbb E[G_k^2]<\infty$. The norm of the contribution from the
incomplete cycle is therefore bounded by
$G_{V_N+1}+L_{V_N+1}\|\bs m\|$.

Put $F_k:=G_k+L_k\|\bs m\|$. Since $V_N+1\leqslant N+1$, for every
$\varepsilon>0$,
\[
\begin{aligned}
\mathbb P\left(
\frac{1}{\sqrt N}
\left\|
\sum_{n=R_{V_N}}^N\widetilde{\bs Z}_n
-(N-R_{V_N}+1)\bs m
\right\|>\varepsilon
\right)
&\leqslant
(N+1)\mathbb P(F_1>\varepsilon\sqrt N)
\\
&\leqslant
\frac{N+1}{\varepsilon^2N}
\mathbb E\left[
F_1^2\mathbf{1}\{F_1>\varepsilon\sqrt N\}
\right]
\longrightarrow 0
\end{aligned}
\]
as $N\to\infty$, where the final convergence follows from
$\mathbb E[F_1^2]<\infty$ and the dominated convergence theorem.
Thus, the contribution from the final incomplete cycle converges to
zero in probability after division by $\sqrt N$.

Since the contribution from the complete cycles converges in
distribution by \eqref{completecycles}, Slutsky's lemma
\cite[Lemma 2.8]{vdV1998} now yields, as $N\to\infty$,
\[
\frac{1}{\sqrt N}
\left(
\sum_{n=1}^N\widetilde{\bs Z}_n-N\bs m
\right)
\xrightarrow{\mathrm d}
\mathcal N(\bs 0,\Sigma).
\]
Moreover, we showed above that, as $N\to\infty$,
\[
\frac{1}{\sqrt N}
\sum_{n=1}^N
(\widetilde{\bs Z}_n-\bs Z_n)
\xrightarrow{\mathbb P}\bs 0.
\]
A second application of Slutsky's lemma therefore gives the same
limiting distribution for the original observations $\bs Z_n$.

We have thus established the desired central limit theorem for
$\check{\bs Z}_N$.

\begin{theorem}\label{CLT1}
As $N\to\infty$,
\[
\check{\bs Z}_N
\xrightarrow{\mathrm d}
\mathcal N(\bs 0,\Sigma).
\]
\end{theorem}

\subsection{Asymptotic normality of estimator}

Having established a central limit theorem for $\bar{\bs Z}_N$, we
can now return to the estimator. Let $\nabla\Psi(\bs z)$ denote the
$d_\theta\times d_Z$ Jacobian matrix of $\Psi$ at $\bs z$, and define
\[
\Sigma_\theta:=
\nabla\Psi(\bs m)\,
\Sigma\,
\nabla\Psi(\bs m)^\top.
\]

\begin{theorem}
As $N\to\infty$,
\[
\sqrt N(\widehat{\bs\theta}_N-\bs\theta)
\xrightarrow{\mathrm d}
\mathcal N(\bs 0,\Sigma_\theta).
\]
\end{theorem}

\begin{proof}
By construction, $\bs\theta=\Psi(\bs m)$ and
$\widehat{\bs\theta}_N=\Psi(\bar{\bs Z}_N)$ eventually almost surely.
The function $\Psi$ consists of sums, products, quotients and matrix
inversions. Under \eqref{eq:ass1}--\eqref{eq:ass3}, the relevant
denominators are nonzero at $\bs m$, while $Q$ and $I-P$ are
nonsingular. Hence $\Psi$ is continuously differentiable in a
neighborhood of $\bs m$. The result now follows from Theorem
\ref{CLT1} and the multivariate delta method
\cite[Theorem 3.1]{vdV1998}.
\end{proof}

The regenerative representation also provides a natural way to
estimate the asymptotic covariance matrix. Specifically, define
\[
\widehat\Sigma_N
:=
\frac{1}{N}
\sum_{k=1}^{V_N}
(\bs W_k-L_k\bar{\bs Z}_N)
(\bs W_k-L_k\bar{\bs Z}_N)^\top.
\]
Since $\bar{\bs Z}_N\to\bs m$ almost surely and both $\bs W_k$ and
$L_k$ have finite second moments, the strong law of large numbers
implies that replacing $\bar{\bs Z}_N$ by $\bs m$ in the expression
for $\widehat\Sigma_N$ does not affect its almost sure limit.
Another application of the strong law, together with \eqref{vas},
then gives
\[
\widehat\Sigma_N
\xrightarrow{\mathrm{a.s.}}
\pi_0\,\mathbb E[\bs U_1\bs U_1^\top]
=\Sigma.
\]
By continuity of the Jacobian of $\Psi$, it follows that
\[
\widehat\Sigma_{\theta,N}
:=
\nabla\Psi(\bar{\bs Z}_N)\,
\widehat\Sigma_N\,
\nabla\Psi(\bar{\bs Z}_N)^\top
\]
is strongly consistent for $\Sigma_\theta$. Thus the asymptotic
normality result can also be used to construct asymptotic confidence
intervals for individual parameters with positive asymptotic variance.

\section{Beyond the basic identifiability conditions}
\label{sec:beyond}

The reconstruction developed above deliberately uses the full
collection of matched end-to-end records in a uniform way. Entry and
exit nodes determine the matrix $Q$, while conditional sojourn times
provide the service-rate information. This leads to a particularly
simple estimator, but it relies on assumptions
\eqref{eq:ass2}--\eqref{eq:ass3}: every node receives external
arrivals, every node has a positive probability of immediate departure,
and self-transitions are excluded. Under these conditions $Q$ is
nonsingular, and the routing matrix can be recovered explicitly from
$Q^{-1}$.

We now take a different approach. Rather than insisting on using all
customer records in the same way, we ask whether weaker assumptions
become possible by exploiting {\it particularly informative features}
of the observations, even if these involve only part of the data. The
answer is not simply that identifiability is lost when
\eqref{eq:ass2}--\eqref{eq:ass3} fail. In some cases, distinct networks
do generate the same end-to-end observations, so that only certain
combinations of the parameters are identifiable. In others, however,
additional information in the same records still suffices to recover
part, or even all, of the network.

We focus in particular on the total population in the network and on
customers that traverse the network in isolation. While maintaining
the stability assumption \eqref{eq:ass1}, we show that these
observations allow substantially weaker conditions on external arrivals
and immediate departures than those required by the direct
reconstruction.

\subsection{Additional information in the end-to-end records}
\label{sec:additional-information}

We begin by describing two sources of information that are available
from the end-to-end records irrespective of whether the reconstruction
based on $Q^{-1}$ is applicable.

\medskip
\noindent
{\it The total population.}
At any time $t$, the total number of customers in the network can be
reconstructed from the end-to-end records: assuming that the network
is initially empty,
\[
M(t):=\sum_n\mathbf{1}\{A_n\leqslant t<D_n\}
     =\sum_{i=1}^d X_i(t).
\]
Let $M:=X_1+\cdots+X_d$ denote its stationary counterpart, and put
$\pi_k:=\mathbb P(M=k)$ for $k\geqslant0$.
By the product-form distribution \eqref{eq:product-form}, $M$ is
the sum of independent geometric random variables with parameters
$\rho_1,\ldots,\rho_d$. Consequently, the stationary distribution
of the total population contains information about the individual
node loads, even though the individual queue lengths are not observed.

\medskip
\noindent
{\it Isolated customers.}
We next consider customers that arrive when the network is empty and
leave before the next external arrival. For the moment, we retain the
assumption that every node receives external arrivals and that
$p_{ii}=0$, but allow $p_{i0}=0$.

Recall that $\Lambda:=\sum_{i=1}^d\lambda_i$. Define the $d\times d$
matrices $G$ and $B$ by $G_{ii}:=-\mu_i$,
$G_{ij}:=\mu_i p_{ij}$ for $i\neq j$, and
$B:=\operatorname{diag}\{\mu_1p_{10},\ldots,\mu_dp_{d0}\}$.
Thus, $G$ describes the motion of a single customer through the
network before departure, while $B$ contains the rates at which the
customer leaves the network. For $r=0,1,\ldots$, define the matrix
$H_r$ by
\[
(H_r)_{ij}
:=
\frac{1}{r!}
\mathbb E\left[
(D_n-A_n)^r
\mathbf{1}\{J_n=j,D_n<A_{n+1}\}
\,\middle|\,
I_n=i,\ M(A_n-)=0
\right].
\]
Every quantity entering this conditional moment is available from the
end-to-end records, so the entries of $H_r$ can be estimated from the
data.

\begin{lemma}\label{lem:H-representation}
For $r=0,1,\ldots$,
\[
H_r=(\Lambda I-G)^{-(r+1)}B.
\]
\end{lemma}

\begin{proof}
Consider a customer that enters an empty network at node~$i$. As long
as no new external customer arrives, its movement through the network
is described by the transient generator $G$. Consequently, the density
that the customer leaves the network from node~$j$ at time $t$ is
$(e^{Gt}B)_{ij}$.

The time until the next external arrival is exponentially distributed
with rate $\Lambda$ and is independent of the customer's movement.
Hence, the density that the customer leaves from node~$j$ at time $t$
and does so before the next external arrival is
$e^{-\Lambda t}(e^{Gt}B)_{ij}$. It follows that
\[
\begin{aligned}
(H_r)_{ij}
&=\frac{1}{r!}\int_0^\infty
t^r e^{-\Lambda t}(e^{Gt}B)_{ij}\,{\rm d}t  \\
&=\left(
\frac{1}{r!}\int_0^\infty
t^r e^{-(\Lambda I-G)t}\,{\rm d}t\,B
\right)_{ij}
=\big((\Lambda I-G)^{-(r+1)}B\big)_{ij},
\end{aligned}
\]
where the last equality follows from the standard matrix-valued
Gamma integral.
\end{proof}

For later use, put $R:=(\Lambda I-G)^{-1}$. By
Lemma~\ref{lem:H-representation},
\begin{equation}
H_r=R^{r+1}B,
\qquad
H_{r+1}=RH_r,
\qquad r=0,1,\ldots.
\label{eq:H-recurrence}
\end{equation}
Thus, the matrices $H_0,H_1,\ldots$, whose entries can all be
estimated from the end-to-end records, contain repeated applications
of the same matrix $R$. If sufficiently many of their columns span
$\mathbb R^d$, the relation $H_{r+1}=RH_r$ determines $R$. This in
turn determines
$G=\Lambda I-R^{-1}$ and $B=R^{-1}H_0$. Since self-transitions are
excluded, the service rates and routing probabilities then follow from
$\mu_i=-G_{ii}$, $p_{ij}=G_{ij}/\mu_i$ for $j\neq i$, and
$p_{i0}=B_{ii}/\mu_i$.

\subsection{Weaker conditions on external arrivals and immediate departures}
\label{sec:rank-identification}

The preceding representation leads to a simple sufficient condition
for full identifiability. Consider the block matrices
\[
\mathcal K
:=
[\,H_0\ H_1\ \cdots\ H_{d-1}\,],
\qquad
\mathcal K_+
:=
[\,H_1\ H_2\ \cdots\ H_d\,].
\]

\begin{theorem}
\label{thm:rank-identification}
Suppose that $\lambda_i>0$ and $p_{ii}=0$ for every
$i=1,\ldots,d$. If
$\operatorname{rank}(\mathcal K)=d$, then the service rates
$\bs\mu$ and routing matrix $P$ are uniquely determined by the
end-to-end observations, even if $p_{i0}=0$ for some nodes.
\end{theorem}

\begin{proof}
Since $H_{r+1}=RH_r$ for every $r\geqslant0$, we have
$\mathcal K_+=R\mathcal K$. Multiplying both sides from the right
by $\mathcal K^\top$ gives
$\mathcal K_+\mathcal K^\top=R\mathcal K\mathcal K^\top$.
By assumption, $\mathcal K$ has full row rank, so
$\mathcal K\mathcal K^\top$ is nonsingular. Hence
\[
R
=
\mathcal K_+\mathcal K^\top
(\mathcal K\mathcal K^\top)^{-1}.
\]
It follows that
$G=\Lambda I-R^{-1}$ and $B=R^{-1}H_0$.
Since self-transitions are excluded, $\mu_i=-G_{ii}$. The routing
probabilities are then recovered from $p_{ij}=G_{ij}/\mu_i$ for
$j\neq i$ and $p_{i0}=B_{ii}/\mu_i$.
\end{proof}

The rank condition in Theorem~\ref{thm:rank-identification} is expressed
in terms of matrices that can be estimated from the data. A natural
question is how restrictive this condition is as a condition on the
underlying network. We first show that for any fixed open routing
matrix the rank condition is satisfied for almost all choices of the
service rates. To this end, observe that by \eqref{eq:H-recurrence},
premultiplication of $\mathcal K$ by $R^{-d}$ gives
$[\,(\Lambda I-G)^{d-1}B\ \cdots\ (\Lambda I-G)B\ B\,]$.
By the binomial expansion, the latter matrix has the same column
space as $[\,B\ GB\ \cdots\ G^{d-1}B\,]$. Hence
\begin{equation}
\operatorname{rank}(\mathcal K)
=
\operatorname{rank}[\,B\ GB\ \cdots\ G^{d-1}B\,].
\label{eq:rank-controllability}
\end{equation}
The right-hand side is the classical controllability rank of the pair
$(G,B)$ and does not depend on the external arrival rates.

\begin{proposition}\label{prop:generic-rank}
Fix a routing matrix $P$ with ${\rm r}(P)<1$ and $p_{ii}=0$ for every
$i=1,\ldots,d$, and external arrival rates $\bs\lambda>\bs 0$.
Then, for $\mathcal K$ as given by \eqref{eq:H-recurrence},
$\operatorname{rank}(\mathcal K)=d$ for Lebesgue-almost every
$\bs\mu\in(0,\infty)^d$. In particular, the network parameters
are identifiable for almost every vector of service rates satisfying
$\bs\mu>\bs\gamma$.
\end{proposition}

\begin{proof}
Put $\bs b:=B\bs 1$ and $\bs p_0:=(p_{10},\ldots,p_{d0})^\top$.
By virtue of \eqref{eq:rank-controllability}, it suffices to show that
$\det[\,\bs b\ G\bs b\ \cdots\ G^{d-1}\bs b\,]$ is a nonzero
polynomial in the service rates, since its zero set then has Lebesgue
measure zero.

Let $\mathcal D:=\{i:p_{i0}>0\}$ denote the set of nodes from which
immediate departure is possible. Since $(I-P)^{-1}\bs p_0=\bs 1$,
every node can reach $\mathcal D$ along a path with positive routing
probabilities. Relabel the nodes in order of nondecreasing distance
to $\mathcal D$. Then every node among the first $n$ nodes can reach
$\mathcal D$ along a path contained in the first $n$ nodes.
Let $P_n$ and $G_n$ be the leading principal submatrices of order $n$
of $P$ and $G$, respectively, and write $\bs p_{0,n}$ and $\bs b_n$
for the corresponding subvectors of $\bs p_0$ and $\bs b$. Put
\[
\bs v_n:=(I-P_n)^{-1}\bs p_{0,n}.
\]
Since ${\rm r}(P_n)\leqslant {\rm r}(P)<1$, the path property just
established implies that $\bs v_n>\bs 0$. Also, $\bs v_n$ does not
depend on the service rates, and $-G_n\bs v_n=\bs b_n$.

We now choose the service rates inductively so that the matrices
\[
C_n:=[\,\bs b_n\ G_n\bs b_n\ \cdots\ G_n^{n-1}\bs b_n\,],
\qquad n=1,\ldots,d,
\]
are nonsingular. For $n=1$ this follows from $p_{10}>0$. Suppose
$C_{n-1}$ is nonsingular and consider
$F_n:=[\,\bs v_n\ \bs b_n\ \cdots\ G_n^{n-2}\bs b_n\,]$.
At $\mu_n=0$, the last row of $G_n$ and the last entry of $\bs b_n$
vanish, so that
\[
\left.F_n\right|_{\mu_n=0}
=
\begin{pmatrix}
* & C_{n-1}\\
(\bs v_n)_n & \bs 0^\top
\end{pmatrix}.
\]
This matrix is nonsingular as $(\bs v_n)_n>0$. By continuity,
$F_n$ remains nonsingular when $\mu_n$ is chosen sufficiently small
and positive. For such a choice, $G_n$ is nonsingular as well, and
$G_nF_n$ differs from $C_n$ only in the sign of its first column.
This completes the induction. In particular, $\det C_d$ is not
identically zero. Restricting the resulting generic rank statement
to the stability region and applying
Theorem~\ref{thm:rank-identification} proves the assertion.
\end{proof}

Proposition~\ref{prop:generic-rank} does not imply that the rank
condition holds for every vector of service rates. To see this,
consider a three-node network with $p_{13}=p_{23}=p_{30}=1$ and
external arrivals at all three nodes. Writing $\bs e_3$ for the
third coordinate vector, we have
\[
\det[\,\bs e_3\ G\bs e_3\ G^2\bs e_3\,]
=
\mu_1\mu_2(\mu_1-\mu_2).
\]
As $B$ has only one nonzero column, the rank condition holds if
and only if $\mu_1\neq\mu_2$. When $\mu_1=\mu_2$, the isolated
customers entering at nodes~1 and~2 have the same sojourn-time
and exit-node distribution. The corresponding rows of every $H_r$
coincide. This does not imply nonidentifiability from the full
end-to-end records, but only that the rank-based reconstruction
does not apply.

It is also possible to give a sufficient condition for the rank
condition to hold for {\it all} admissible choices of the service
rates and routing probabilities, in terms of the routing graph
alone. As above, let $\mathcal D$ denote the set of nodes allowing
immediate departure, and for node $j$, let
$\mathcal P(j):=\{i:p_{ij}>0\}$ be the set of its immediate predecessors.
Initially mark all nodes in $\mathcal D$. Whenever a marked node
has exactly one unmarked predecessor, mark that predecessor.
Repeat this step as long as possible. This is the zero-forcing rule
on the reversed routing graph; see \cite{Monshizadeh2014} for the
connection between zero forcing and controllability.

\begin{proposition}\label{prop:graph-rank}
Suppose $p_{ii}=0$ for every $i=1,\ldots,d$. If the above marking
procedure marks all nodes, then, with $\mathcal K$ as given by
\eqref{eq:H-recurrence}, $\operatorname{rank}(\mathcal K)=d$
for every positive vector of service rates and every admissible
choice of routing probabilities with the prescribed graph and exit
set.
\end{proposition}

\begin{proof}
Let $\mathcal V$ be the column space of
$[\,B\ GB\ \cdots\ G^{d-1}B\,]$. By the Cayley--Hamilton theorem,
$G\mathcal V\subseteq\mathcal V$. Initially $\bs e_j\in\mathcal V$
for every $j\in\mathcal D$, since $B\bs e_j=\mu_jp_{j0}\bs e_j$.
Suppose the current set of marked nodes is $\mathcal S$ and
$j\in\mathcal S$ has exactly one unmarked predecessor $i$.
Since
\[
G\bs e_j+\mu_j\bs e_j
=\mu_i p_{ij}\bs e_i+
\sum_{k\in\mathcal P(j)\cap\mathcal S}\mu_kp_{kj}\bs e_k,
\]
we can recover $\bs e_i$ as a linear combination of vectors in
$\mathcal V$. Induction now shows that $\mathcal V=\mathbb R^d$ if
all nodes are marked, and the result follows from
\eqref{eq:rank-controllability}.
\end{proof}

For instance, in a tandem with departures only from the last node,
the marking procedure proceeds from the last node to the first.
The rank condition therefore holds irrespective of the service rates.
The proposition gives a sufficient graph condition; we do not pursue
a full characterization here.

The matrices $H_r$ have direct empirical counterparts. For
$r=0,1,\ldots$, define
\[
(\widehat H_{r,N})_{ij}
:=
\frac{
\displaystyle
\sum_{n=1}^{N-1}
(D_n-A_n)^r
\mathbf{1}\{
I_n=i,\,
M(A_n-)=0,\,
J_n=j,\,
D_n<A_{n+1}
\}
}{
\displaystyle
r!\sum_{n=1}^{N-1}
\mathbf{1}\{I_n=i,\ M(A_n-)=0\}
},
\]
whenever the denominator is positive. Put
\[
\widehat{\mathcal K}_N
:=
[\,\widehat H_{0,N}\ \widehat H_{1,N}\ \cdots\
\widehat H_{d-1,N}\,],
\qquad
\widehat{\mathcal K}_{+,N}
:=
[\,\widehat H_{1,N}\ \widehat H_{2,N}\ \cdots\
\widehat H_{d,N}\,].
\]
Whenever the required inverses exist, define
\[
\widehat R_N
:=
\widehat{\mathcal K}_{+,N}\widehat{\mathcal K}_N^\top
\big(
\widehat{\mathcal K}_N\widehat{\mathcal K}_N^\top
\big)^{-1},
\]
and subsequently
\[
\widehat G_N
:=
\widehat\Lambda_N I-\widehat R_N^{-1},
\qquad
\widehat B_N
:=
\widehat R_N^{-1}\widehat H_{0,N}.
\]
The service rates and routing probabilities are then estimated by
\[
\widehat\mu_{i,N}
:=-(\widehat G_N)_{ii},
\qquad
\widehat p_{ij,N}
:=
\frac{(\widehat G_N)_{ij}}{\widehat\mu_{i,N}},
\quad j\neq i,
\qquad
\widehat p_{i0,N}
:=
\frac{(\widehat B_N)_{ii}}{\widehat\mu_{i,N}}.
\]
Thus the rank condition yields an explicit reconstruction without
requiring the selection of a particular set of linearly independent
columns.

By the renewal-reward theorem applied to the regeneration cycles
introduced in Section~\ref{sec:clt}, $\widehat H_{r,N}\to H_r$ almost
surely for each fixed $r$. Under the conditions of
Theorem~\ref{thm:rank-identification}, the denominators are nonzero and
the required matrices are nonsingular eventually almost surely.
By continuity, the resulting estimators of the service rates and
routing probabilities are strongly consistent.

\begin{remark}\em
Theorem~\ref{thm:rank-identification} shows that the condition
$p_{i0}>0$ for every node in \eqref{eq:ass3} is sufficient for the
simple reconstruction based on $Q^{-1}$, but is not necessary for
identifiability from the full end-to-end records. A node from which
immediate departure is impossible may still be identified through
customers that subsequently reach nodes from which departure is
possible. By time reversal, there is a dual possibility: some nodes
need not receive external arrivals either. The following
corollary makes this dual statement explicit.
\hfill$\Diamond$
\end{remark}

Let $H_r^{\leftarrow}$ denote the matrices $H_r$ associated with the
time-reversed network, and define the corresponding block matrix
\[
\mathcal K^{\leftarrow}
:=
[\,H_0^{\leftarrow}\ H_1^{\leftarrow}\ \cdots\
H_{d-1}^{\leftarrow}\,].
\]

\begin{corollary}
\label{cor:reverse-rank}
Suppose that $\gamma_i>0$, $p_{i0}>0$, and $p_{ii}=0$ for every
$i=1,\ldots,d$. If
$\operatorname{rank}(\mathcal K^{\leftarrow})=d$, then the service
rates $\bs\mu$ and routing matrix $P$ are identifiable from the
end-to-end observations, even if $\lambda_i=0$ for some nodes.
\end{corollary}

\begin{proof}
By the time-reversal argument in Remark~\ref{rem:time-reversal},
the reversed network is again a Jackson network, with parameters
given by \eqref{eq:time-reversal}, and the reversed end-to-end
records are of the same form as the original records.
Since $\gamma_i>0$ and $p_{i0}>0$ for every $i$, we have
$\lambda_i^{\leftarrow}>0$ for every $i$, while $p_{ii}=0$ is
preserved under time reversal.
Theorem~\ref{thm:rank-identification} therefore identifies the
parameters of the reversed network under the stated rank condition.
Applying the time-reversal relations \eqref{eq:time-reversal}
once more yields the original network parameters.
\end{proof}

For fixed $P$ and $\bs\lambda$, the reversed routing matrix and
external arrival rates in \eqref{eq:time-reversal} do not depend on
$\bs\mu$. Proposition~\ref{prop:generic-rank} therefore shows that
the rank condition in Corollary~\ref{cor:reverse-rank} holds for
almost every stable vector of service rates under its remaining
assumptions. Proposition~\ref{prop:graph-rank} also applies to the
reversed network: in the original routing graph the dual marking
procedure starts at nodes receiving external arrivals and follows
unique unmarked successors.

\begin{example}\em
Consider a two-node tandem with external arrivals at both nodes. Node~1
is the upstream station and node~2 the downstream station: after service
at node~1 a customer moves to node~2, and after service at node~2 it
leaves the network. Thus $p_{12}=1$ and $p_{20}=1$, with all other
internal routing probabilities equal to zero. External arrivals occur
at rates $\lambda_1,\lambda_2>0$, and we assume that the service rates
are such that the network is stable.

Customers entering at node~2 visit only the downstream station, whereas
customers entering at node~1 traverse both stations. Nevertheless, every
customer leaves the network from node~2. Hence
$q_{12}=q_{22}=1$ and $q_{11}=q_{21}=0$, so that $Q$ has rank one.
The reconstruction developed in Section~\ref{esti}, which relies on
$Q^{-1}$, therefore does not apply.

The isolated-customer observations contain more information. Writing
$\Lambda:=\lambda_1+\lambda_2$, the single-customer dynamics are
described by
$G_{11}=-\mu_1$, $G_{22}=-\mu_2$, $G_{12}=\mu_1$, and $G_{21}=0$,
while $B_{22}=\mu_2$ and all other entries of $B$ are zero. Since
$B$ has only one nonzero column, the nonzero columns of $H_0$ and
$H_1$ are proportional to $R\bs e_2$ and $R^2\bs e_2$,
respectively. Moreover,
\[
\det[\,R\bs e_2\ \ R^2\bs e_2\,]
=
-\frac{\mu_1}
{(\Lambda+\mu_1)^2(\Lambda+\mu_2)^2}
<0.
\]
It follows that
$\operatorname{rank}[\,H_0\ H_1\,]=2$, so
Theorem~\ref{thm:rank-identification} applies. Thus both service rates
and the routing matrix are identifiable and can be estimated by the
reconstruction above, even though the entry-to-exit matrix $Q$ is
singular and immediate departure from the upstream node is impossible.

By Corollary~\ref{cor:reverse-rank}, the dual situation is covered as
well. In the time-reversed version of this example, external arrivals
occur only at node~2, whereas departure is possible from both nodes;
the network parameters are again identifiable.
\hfill$\Diamond$
\end{example}

\begin{remark}\em
The preceding results are still only {\it sufficient} conditions for
full identifiability. In particular, identifiability may hold even when
some nodes neither receive external arrivals nor allow immediate
departure from the network. Consider a two-node network without self-transitions, with
$\lambda_1=\lambda>0$ and $\lambda_2=0$. After service at node~1, a
customer leaves with probability $q\in(0,1)$ and moves to node~2
otherwise; after service at node~2 it returns to node~1. Thus
$p_{10}=q$, $p_{12}=1-q$, $p_{21}=1$, and $p_{20}=0$.

Let $T$ denote the passage time through the network of a single
customer starting at node~1, in the absence of further external
arrivals, and let $E$ be the time until the next external arrival.
For $r=0,1,2$, the isolated-customer observations identify
\[
\ell_r
:=
\frac{1}{r!}\,
\mathbb E\big[T^r{\bf1}\{T<E\}\big]
=
\frac{1}{r!}\,
\mathbb E\big[T^r e^{-\lambda T}\big];
\]
these are precisely the isolated-customer moments introduced in
Section~\ref{sec:additional-information}, restricted to the entry
and exit node~1, i.e., $\ell_r=(H_r)_{11}$. Writing $L(s):=\mathbb E e^{-sT}$, observe that
$\ell_0=L(\lambda)$, $\ell_1=-L'(\lambda)$, and
$\ell_2=L''(\lambda)/2$. A first-step calculation gives
\[
L(s)
=
\frac{\mu_1q(s+\mu_2)}
{s^2+(\mu_1+\mu_2)s+\mu_1\mu_2q}
=
\frac{as+b}{s^2+cs+b},
\]
with $a:=\mu_1q$, $b:=\mu_1\mu_2q$, and $c:=\mu_1+\mu_2$.
Evaluating $(s^2+cs+b)L(s)=as+b$ and its first two derivatives at
$s=\lambda$, and dividing the equation corresponding to the second
derivative by two, gives three linear equations for $a,b,c$, whose
coefficient matrix has determinant
\[
\frac{\lambda^3\mu_1^2q(1-q)}
{\big(\lambda^2+\lambda(\mu_1+\mu_2)+\mu_1\mu_2q\big)^3}>0.
\]
Thus $\ell_0,\ell_1,\ell_2$ determine $a,b,c$, and hence
\[
\mu_2=\frac{b}{a},
\qquad
\mu_1=c-\frac{b}{a},
\qquad
q=\frac{a}{\mu_1}.
\]
The complete set of network parameters is therefore identifiable, even
though node~2 neither receives external arrivals nor allows immediate
departure.

Observe that this example falls outside both
Theorem~\ref{thm:rank-identification} and
Corollary~\ref{cor:reverse-rank}.
A full characterization when some nodes may receive no external
arrivals and some may have zero probability of immediate departure
appears considerably more involved, and we do not pursue minimal
conditions here.
\hfill$\Diamond$
\end{remark}

\subsection{Examples and limits of identifiability}
\label{sec:examples-identification}

The preceding results show that failure of the conditions used in
Section~\ref{esti} does not by itself imply nonidentifiability. We next
use two simple two-node networks to illustrate both genuine
nonidentifiability and the additional information contained in the
end-to-end observations. Two parameter vectors $\bs\theta$ and $\bs\theta'$ are
observationally equivalent if they induce the same joint distribution
of $(\bs Y_n)_{n\geqslant 1}$.

In both examples, the structural form of the network is assumed known:
the statistician knows the number of nodes, which nodes receive external
arrivals, and which transitions are possible, but not the service rates
or, where applicable, the routing probabilities. The first example
gives a clean instance of observational equivalence even within such a
known network structure. The second illustrates how the stationary
population distribution and isolated-customer observations complement
one another.

\subsubsection{A tandem without feedback}

Suppose the network is known to be a two-node tandem in which external
customers arrive only at node~1, at rate $\lambda$, then move from
node~1 to node~2 and leave the network after completing service at
node~2. The unknown parameters are the service rates $\mu_1$ and
$\mu_2$. Since every customer enters at node~1 and exits from node~2,
the entry and exit nodes provide no information about these rates.

The total population process, however, can be reconstructed from the
end-to-end records. In stationarity, $M=X_1+X_2$, where $X_1$ and
$X_2$ are independent geometric random variables with parameters
$\rho_i=\lambda/\mu_i$, $i=1,2$. Then
\[
\pi_0=(1-\rho_1)(1-\rho_2),
\qquad
\pi_1=\pi_0(\rho_1+\rho_2).
\]
Consequently, the stationary distribution of $M$ determines
$\rho_1+\rho_2=\pi_1/\pi_0$ and
$\rho_1\rho_2=\pi_0-1+\pi_1/\pi_0$. The two loads are therefore the
roots of
\[
x^2-\frac{\pi_1}{\pi_0}x+
\left(\pi_0-1+\frac{\pi_1}{\pi_0}\right)=0.
\]
Since $\lambda$ is identified from the external arrival process, the
end-to-end records determine the unordered pair
$\{\mu_1,\mu_2\}$.

The ordering of these rates cannot be recovered. By \cite{Weber1979},
conditional on any given external arrival sequence, exchanging the two
service stations leaves the distribution of the departure sequence
unchanged. Since customers cannot overtake one another, the joint
distribution of the matched records is unchanged.
Hence $(\mu_1,\mu_2)$ and $(\mu_2,\mu_1)$ are observationally
equivalent.

Thus, even when the tandem structure itself is known, the service
rates are identified only up to permutation: the observations
determine which two rates are present in the network, but not which
rate belongs to which position in the tandem.

\subsubsection{A tandem with feedback}

Suppose now that the network structure is known to be as follows.
External customers arrive only at node~1, at rate $\lambda$, and move
from node~1 to node~2 after service. Upon completing service at
node~2, a customer returns to node~1 with an unknown probability $r$
and leaves the network with probability $q:=1-r$. The service rates
$\mu_1$ and $\mu_2$ are also unknown.

The traffic equations give $\gamma_1=\gamma_2=\lambda/q$, and hence
\[
\rho_i=\frac{\lambda}{q\mu_i},
\qquad i=1,2.
\]
As in the tandem without feedback, the stationary distribution of the
total population determines the unordered pair
$\{\rho_1,\rho_2\}$. Equivalently, it determines
$\{q\mu_1,q\mu_2\}$, but does not separate the departure probability
$q$ from the service rates.

To identify $q$, consider an isolated customer. Let
\[
h:=
\mathbb P\big(
D_n<A_{n+1}\mid M(A_n-)=0
\big),
\]
the probability that a customer arriving to an empty network leaves
before the next external arrival. This probability can be estimated
from the end-to-end records.
Let $u_i$ denote the probability of leaving the network before the
next external arrival when the customer is alone in the network and
is about to receive service at node~$i$. A first-step argument gives
\[
u_1=\frac{\mu_1}{\mu_1+\lambda}u_2,
\qquad
u_2=\frac{\mu_2}{\mu_2+\lambda}(q+ru_1).
\]
Since a customer arriving to an empty network starts at node~1, we
have $h=u_1$. Solving these equations and using
$\mu_i=\lambda/(q\rho_i)$ gives
\[
h=
\frac{q\mu_1\mu_2}
{\lambda^2+\lambda(\mu_1+\mu_2)+q\mu_1\mu_2}
=
\frac{1}{1+\rho_1+\rho_2+q\rho_1\rho_2}.
\]
It follows that
\[
q=
\frac{h^{-1}-1-\rho_1-\rho_2}{\rho_1\rho_2}.
\]
Thus $q$, and hence the feedback probability $r=1-q$, is identified.
Once $q$ is known, the unordered pair of service rates follows from
\[
\{\mu_1,\mu_2\}
=
\left\{
\frac{\lambda}{q\rho_1},
\frac{\lambda}{q\rho_2}
\right\}.
\]

This example illustrates the additional identifying power of
isolated-customer observations. The stationary population distribution
identifies the loads but cannot separate the feedback probability from
the service rates. The additional probability $h$ resolves this
ambiguity and identifies both the feedback probability and the
unordered pair of service rates.

The argument does not establish whether the full matched end-to-end
records also determine which service rate belongs to which node.
Unlike in the tandem without feedback, customers may overtake one
another through repeated feedback cycles, so the interchangeability
argument used above does not apply directly. We therefore leave this
question open here.

\subsection{Number of nodes}
\label{sec:unknown-d}

Thus far, the number of nodes $d$ has been assumed known. Under
\eqref{eq:ass2}, this is not a substantive restriction: since every
node receives external arrivals, all node labels eventually appear in
the observed entry records. The question becomes nontrivial in the
more general settings considered in this section, where some internal
nodes may have no direct external arrivals and are therefore not
revealed by the boundary labels. We now show that the total-population
process can nevertheless contain information about the number of such
hidden nodes.

To keep the observation scheme simple, suppose throughout this
subsection that the network is empty when observation begins, so that
$M(0)=0$. The total-population process can then be reconstructed
exactly from the observed arrival and departure times.

Put $h_k:=\pi_k/\pi_0$.
By the product-form distribution \eqref{eq:product-form}, the
generating function of the normalized probabilities $h_k$ is given by
\[
\sum_{k=0}^{\infty}h_kz^k
=
\prod_{i=1}^d\frac{1}{1-\rho_i z}.
\]
Let $a_j$ denote the $j$-th elementary symmetric polynomial in
$\rho_1,\ldots,\rho_d$, that is,
\[
a_j
:=
\sum_{1\leqslant i_1<\cdots<i_j\leqslant d}
\rho_{i_1}\cdots\rho_{i_j},
\qquad j=1,\ldots,d.
\]
Then
\[
\prod_{i=1}^d(1-\rho_i z)
=
1-a_1z+a_2z^2-\cdots+(-1)^da_dz^d.
\]
Multiplying the generating function by this polynomial and equating
coefficients of $z^k$ gives, for $k\geqslant d$,
\[
h_k
=
a_1h_{k-1}
-a_2h_{k-2}
+\cdots
+(-1)^{d+1}a_dh_{k-d}.
\]
Thus $(h_k)$ satisfies a linear recurrence of order at most $d$.
If all $\rho_i$ are strictly positive, its order is exactly $d$.
Consequently, the stationary distribution of the total population
identifies the number of positively loaded nodes. Nodes with zero load
cannot be detected from $M$ and should therefore not be counted in
this statement.

The same argument also identifies the corresponding loads. Indeed,
equating the coefficients of $z^k$ for $k=1,\ldots,d$ gives,
recursively,
\[
a_k
=
(-1)^{k+1}
\left(
h_k-\sum_{j=1}^{k-1}(-1)^{j+1}a_jh_{k-j}
\right),
\qquad k=1,\ldots,d,
\]
where $h_0=1$. Once $a_1,\ldots,a_d$ have been recovered, the loads
$\rho_1,\ldots,\rho_d$ are the roots of
\[
x^d-a_1x^{d-1}+a_2x^{d-2}
-\cdots+(-1)^da_d=0.
\]
Hence the stationary distribution of $M$ identifies the unordered
collection $\{\rho_1,\ldots,\rho_d\}$.

These observations lead directly to estimators. Since $M(0)=0$, the
values $M(A_n-)$ can be reconstructed exactly from the end-to-end
records. Under stability, their long-run empirical distribution
converges to the stationary distribution seen by external arrivals,
which by {\sc Pasta} coincides with the stationary distribution of $M$.
We may therefore put
\[
\widehat\pi_{k,N}
:=
\frac{1}{N}\sum_{n=1}^N
\mathbf{1}\{M(A_n-)=k\},
\qquad
\widehat h_{k,N}
:=
\frac{\widehat\pi_{k,N}}{\widehat\pi_{0,N}}.
\]
If $d$ is known, replacing $h_k$ by $\widehat h_{k,N}$ in the
recursion above yields
$\widehat a_{1,N},\ldots,\widehat a_{d,N}$. The unordered collection
of loads can then be estimated by the roots of
\[
x^d-\widehat a_{1,N}x^{d-1}
+\widehat a_{2,N}x^{d-2}
-\cdots+(-1)^d\widehat a_{d,N}=0.
\]

When $d$ is unknown, the recurrence structure suggests a natural
model-order selection procedure. Suppose that an upper bound $D$
on the number of positively loaded nodes is available, and consider
the  {\it Hankel matrix} of dimension $D\times D$:
\[
\mathcal H_D:=(h_{r+s})_{r,s=0}^{D-1}.
\]
If all loads are strictly positive, then for $D\geqslant d$ the
theoretical rank of $\mathcal H_D$ is $d$. Indeed, the recurrence
implies that every column after the first $d$ columns is a linear
combination of its predecessors, so the rank is at most $d$.
If $\mathcal H_d$ were singular, a nontrivial linear combination of
its columns would vanish. By the recurrence, this same linear
combination would vanish for all subsequent rows of the infinite
Hankel matrix. This would give a recurrence of order strictly smaller
than $d$, contradicting the fact that the generating function of
$(h_k)$ has denominator of degree $d$ and constant numerator.

Replacing $h_k$ by $\widehat h_{k,N}$ gives the empirical matrix
$\widehat{\mathcal H}_{D,N}$, so that $d$ can in principle be
estimated from its singular values. Singular values that are zero
theoretically will generally not be exactly zero in a finite sample,
so a natural procedure is to count those exceeding a threshold that
decreases with $N$. Having selected the model order, the unordered
collection of loads can subsequently be estimated by the root
construction above.

A full analysis of this model-selection procedure is beyond our
present scope. Nevertheless, the argument shows that even when the
boundary labels do not reveal all internal nodes, the end-to-end
records may still identify both the number of positively loaded nodes
and their unordered loads.

\subsection{Uncoupled arrival and departure records}
\label{sec:uncoupled}

Thus far, we have assumed that the arrival and departure of each
customer can be matched. We finally consider the weaker observation
scheme in which the marked arrival process $(A_n,I_n)$ and the marked
departure process are observed separately, without knowing which
departure corresponds to which arrival. Write
$(\bar D_m,\bar J_m)$ for the departures in chronological order. As
in the preceding subsection, suppose that the network is empty when
observation begins, so that $M(0)=0$.

The direct reconstruction of Section~\ref{esti} no longer applies.
Indeed, without customer matching, the empirical entry-to-exit
probabilities and conditional mean sojourn times used in that
reconstruction cannot be formed directly. The two main sources of
additional information exploited in this section, however, remain available.

First, the total-population process can still be reconstructed exactly.
Let
\[
N_A(t):=\sum_n\mathbf{1}\{A_n\leqslant t\},
\qquad
N_D(t):=\sum_m\mathbf{1}\{\bar D_m\leqslant t\}.
\]
Since $M(0)=0$, we have
$M(t)=N_A(t)-N_D(t)$.
Consequently, all arguments based only on the total population remain
applicable. In particular, the results of
Section~\ref{sec:unknown-d} continue to hold: the stationary
distribution of $M$ identifies the number of positively loaded nodes
and their unordered loads, and the same estimators can be constructed
from the uncoupled records.

Second, isolated-customer observations recover their own
arrival--departure matching. For each arrival $A_n$, let
$m(n):=\min\{m:\bar D_m>A_n\}$, and write
$D_n^\star:=\bar D_{m(n)}$ and $J_n^\star:=\bar J_{m(n)}$ for the
first departure after $A_n$ and its exit node. If
$M(A_n-)=0$ and $D_n^\star<A_{n+1}$, then customer $n$ is the only
customer that can depart before the next external arrival. Hence
$D_n^\star=D_n$ and $J_n^\star=J_n$.

As a consequence, the matrices $H_r$ introduced in
Section~\ref{sec:additional-information} remain estimable under the
uncoupled observation scheme. Their entries can equivalently be
written as
\[
(H_r)_{ij}
=
\frac{1}{r!}
\mathbb E\left[
(D_n^\star-A_n)^r
\mathbf{1}\{J_n^\star=j,D_n^\star<A_{n+1}\}
\,\middle|\,
I_n=i,\ M(A_n-)=0
\right].
\]
Indeed, on the event appearing in this conditional expectation,
$D_n^\star$ and $J_n^\star$ coincide with the departure time and exit
node of customer $n$. The representation \eqref{eq:H-recurrence} therefore remains available
for inference even when arrivals and departures cannot be matched
customer by customer.

\begin{corollary}
\label{cor:uncoupled}
Suppose that only the marked arrival and departure processes are
observed, without customer matching. If $\lambda_i>0$ and $p_{ii}=0$
for every $i=1,\ldots,d$, and
\[
\operatorname{rank}[\,H_0\ H_1\ \cdots\ H_{d-1}\,]=d,
\]
then the service rates $\bs\mu$ and routing matrix $P$ are identifiable
from the uncoupled records.
\end{corollary}

\begin{proof}
The total-population process identifies which arrivals find the network
empty. For such an arrival, any departure before the next external
arrival necessarily belongs to that customer. Hence the matrices
$H_r$ are identifiable from the uncoupled records, and the result
follows directly from Theorem~\ref{thm:rank-identification}.
\end{proof}

By Proposition~\ref{prop:generic-rank}, this result yields generic
identifiability even from uncoupled records: for any fixed open
routing matrix without self-transitions, if every node receives
external arrivals, the rank condition holds for almost every
stable vector of service rates.

The same estimator can therefore be constructed from the uncoupled
records. Indeed, whenever an arrival finds the network empty and the
first subsequent departure occurs before the next external arrival, that
departure must belong to the arriving customer. Hence, on precisely the
observations used to construct $\widehat H_{r,N}$, the departure time and
exit node are known despite the absence of customer identifiers. The
empirical matrices $\widehat H_{r,N}$ can therefore be formed exactly as
in Section~\ref{sec:rank-identification} and inserted into the same
reconstruction of $R$, $G$, $B$, $P$, and $\bs\mu$.

This weaker observation scheme highlights an important difference
between the two identifiability mechanisms considered in the paper.
The direct reconstruction of Section~\ref{esti} relies essentially on
customer matching. By contrast, the principal sources of information
used in the present section do not: the total population is determined by the arrival and
departure counts, while isolated customers automatically reveal their
own matching. Thus substantial identifiability remains possible even
when customer identities are lost at departure.

\section{Numerical illustrations}
\label{sec:numerics}

We conclude with a few stylized simulation experiments that illustrate the
main mechanisms developed above. All simulations start from an empty network.
For a sample consisting of the first $N$ external arrivals, we continue the
simulation until all of these customers have departed, so that their sojourn
times are not censored. Except where stated otherwise, the reported results
are based on $1\,000$ independent replications. We use the plug-in estimators
from the preceding sections and do not project finite-sample estimates back
onto the parameter space.

\subsection{Direct reconstruction and asymptotic normality}

We first consider a three-node network satisfying
\eqref{eq:ass1}--\eqref{eq:ass3}. We take
$\bs\lambda=(0.4,0.3,0.2)^\top$ and
$\bs\mu=(1,0.95,0.8)^\top$. The nonzero internal routing probabilities are
$p_{12}=p_{32}=0.25$, $p_{13}=0.15$, $p_{21}=p_{23}=0.20$, and
$p_{31}=0.10$; all remaining $p_{ij}$, $i,j=1,2,3$, are equal to zero. The
corresponding total arrival rates are approximately
$\bs\gamma=(0.546,0.534,0.389)^\top$.

\begin{center}
\begin{minipage}[c]{0.6\textwidth}
\centering
\small
\setlength{\tabcolsep}{3.5pt}
\begin{tabular}{c|c|ccc}
\hline
quantity & true value & $N=1\,000$ & $N=5\,000$ & $N=20\,000$\\
\hline
$\lambda_1$ & 0.400 & 0.400 (0.020) & 0.400 (0.009) & 0.400 (0.004)\\
$p_{12}$     & 0.250 & 0.250 (0.036) & 0.250 (0.016) & 0.250 (0.008)\\
$p_{31}$     & 0.100 & 0.099 (0.038) & 0.099 (0.017) & 0.100 (0.009)\\
$\mu_1$      & 1.000 & 1.013 (0.072) & 1.002 (0.032) & 1.000 (0.017)\\
$\mu_3$      & 0.800 & 0.816 (0.073) & 0.803 (0.031) & 0.801 (0.017)\\
\hline
\end{tabular}
\captionof{table}{Direct reconstruction. Monte Carlo mean with standard
deviation in parentheses.}
\label{tab:num-direct}
\end{minipage}
\hfill
\begin{minipage}[c]{0.37\textwidth}
\centering
\includegraphics[width=\linewidth,height=0.92\linewidth]{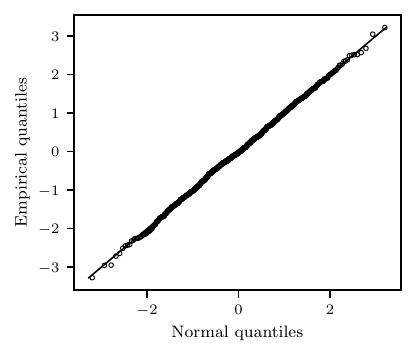}
\captionof{figure}{Q--Q plot.}
\label{fig:num-direct-qq}
\end{minipage}
\end{center}

\medskip

Table~\ref{tab:num-direct} reports the Monte Carlo mean and standard deviation
of a representative selection of parameters. The estimates are already nearly
unbiased for moderate $N$, and their standard deviations decrease at the
expected $N^{-1/2}$ rate. For example, $\sqrt N$ times the empirical standard
deviation of $\widehat p_{12,N}$ equals $1.13$, $1.10$, and $1.14$ for
$N=1\,000$, $5\,000$, and $20\,000$, respectively. For
$\widehat\mu_{1,N}$ the corresponding values are $2.27$, $2.27$, and $2.36$.
Figure~\ref{fig:num-direct-qq} gives a Q--Q plot based on
$1\,000$ independent replications of $\widehat\mu_{1,N}$
at $N=20\,000$, after centering and scaling by the Monte
Carlo mean and standard deviation. The plot confirms the
approximate normality of the estimator.

\subsection{Recovery of a larger network}We next illustrate the direct reconstruction on a somewhat larger
network. Consider a ring with $d=20$ nodes, where external arrivals
occur at rate $\lambda_i=0.1$ at every node, service rates are
$\mu_i=0.5$, and the routing probabilities are $p_{i,i+1}=0.6$
and $p_{i0}=0.4$, with node indices interpreted modulo $20$.
All other routing probabilities are zero. Thus all nodes have total
arrival rate $0.25$ and traffic intensity $0.5$.

\medskip

\begin{center}
\begin{minipage}[c]{0.49\textwidth}
\centering
\includegraphics[width=\linewidth]{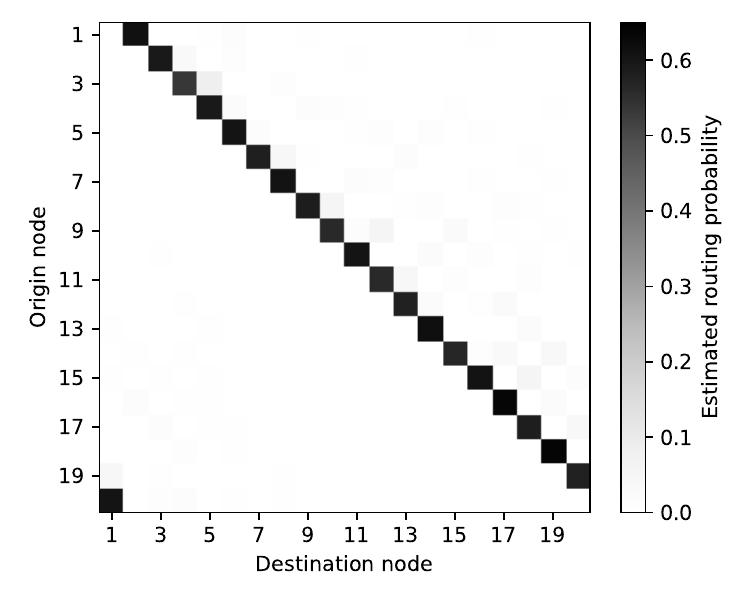}
\end{minipage}
\hfill
\begin{minipage}[c]{0.49\textwidth}
\centering
\includegraphics[width=\linewidth]{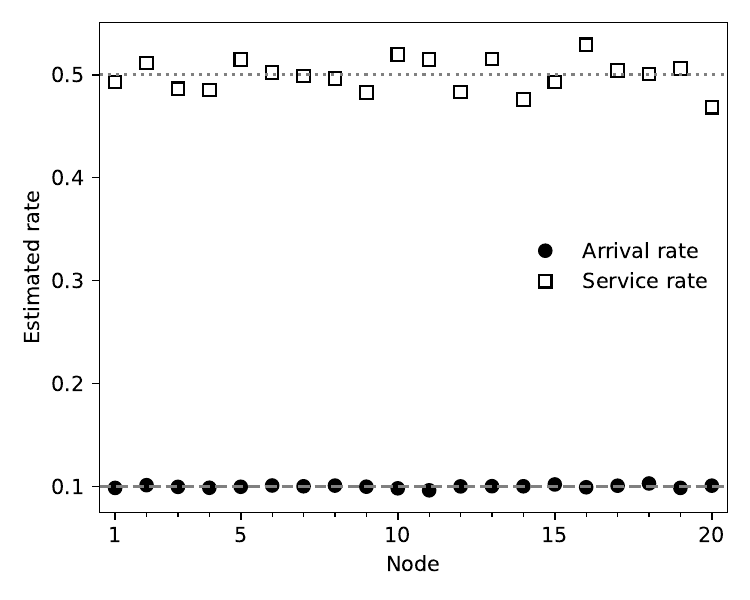}
\end{minipage}

\captionof{figure}{Recovery of the $20$-node ring at $N=50\,000$.
Left: estimated routing matrix. Right: node-specific estimates of the
external arrival and service rates. The estimation does not use the ring
structure, sparsity, or homogeneity of the network.}
\label{fig:ring-recovery}
\end{center} 

\medskip

Importantly, none of this symmetry or sparsity is imposed in the
estimation. We estimate all node-specific arrival and service rates and
the entire routing matrix separately, exactly as in Section~\ref{esti}.
Thus the estimator is not informed that the network is a ring, that the
arrival and service rates are identical across nodes, or that each node
has only one possible internal destination. In particular, this experiment
also illustrates topology recovery: the locations of the zero and nonzero
entries of the routing matrix are not supplied to the estimator, but have
to be inferred from the end-to-end observations. Since the routing matrix
is directed, this also reveals the direction of the immediate customer
flows between nodes.

Figure~\ref{fig:ring-recovery} shows the results for a representative run
with $N=50\,000$. The estimated routing matrix clearly reveals the ring:
for every node, the dominant estimated routing probability points to its
successor, while the remaining entries are small. The right panel shows
the separately estimated arrival and service rates. Despite not imposing
homogeneity, the estimates cluster closely around the common true values
$0.1$ and $0.5$.

To assess whether this behavior is representative, we repeated the
experiment $100$ times. At each of $N=10\,000$, $20\,000$, and
$50\,000$, the largest estimated internal-routing probability identified
the correct successor at all $20$ nodes in every replication. The mean
absolute value of the estimated off-ring routing probabilities decreases
from $0.0136$ at $N=10\,000$ to $0.0094$ at $N=20\,000$ and $0.0059$ at
$N=50\,000$. Thus the unrestricted reconstruction accurately reveals the
underlying directed ring, without using its sparsity or structure
in advance.

\subsection{A singular entry-to-exit matrix}
We next return to the two-node tandem following
Theorem~\ref{thm:rank-identification}. Node~1 is the upstream station
and node~2 the downstream station: after service at node~1 a customer
moves to node~2, and after service at node~2 it leaves the network.
External arrivals occur at both nodes. We take
$\bs\lambda=(0.2,0.3)^\top$ and $\bs\mu=(1,1.2)^\top$, with
$p_{12}=1$ and all other internal routing probabilities equal to zero.
Customers entering at node~2 visit only the downstream station, whereas
customers entering at node~1 traverse both stations. Every customer
nevertheless leaves from node~2, so $q_{12}=q_{22}=1$ and
$q_{11}=q_{21}=0$. Hence $Q$ has rank one and the direct reconstruction
from Section~\ref{esti} is unavailable.

The isolated-customer quantities, however, remain informative. The
matrix $[\,H_0\ H_1\,]$ has smallest singular value approximately
$0.202$, and Table~\ref{tab:num-rank} shows that its empirical
counterpart remains well separated from singularity. At the same time,
the smallest singular value of $\widehat Q_N$ is exactly zero in every
replication. The same table reports the resulting estimates of
$\mu_1$, $\mu_2$, and $p_{12}$, which converge toward their true values
as the sample size increases. Thus, although the entry-to-exit matrix
contains too little information for the direct reconstruction, the
isolated-customer observations still distinguish the two service
stations and allow the network parameters to be estimated.

\begin{center}\vspace{2mm}
\begin{minipage}{0.88\textwidth}
\centering
\small
\setlength{\tabcolsep}{4pt}
\begin{tabular}{c|c|ccc}
\hline
quantity & true value & $N=1\,000$ & $N=5\,000$ & $N=20\,000$\\
\hline
$\sigma_{\min}(Q)$
& 0
& 0
& 0
& 0\\
$\sigma_{\min}([\,H_0\ H_1\,])$
& 0.202
& 0.199 (0.032)
& 0.201 (0.014)
& 0.202 (0.007)\\
$\mu_1$
& 1.000
& 1.151 (0.537)
& 1.026 (0.162)
& 1.008 (0.076)\\
$\mu_2$
& 1.200
& 1.208 (0.298)
& 1.198 (0.111)
& 1.199 (0.053)\\
$p_{12}$
& 1.000
& 1.012 (0.174)
& 0.999 (0.073)
& 0.999 (0.037)\\
\hline
\end{tabular}
\captionof{table}{Rank-based reconstruction. Monte Carlo means with
standard deviations in parentheses. \vspace{2mm}}
\label{tab:num-rank}
\end{minipage}
\end{center}

This tandem also illustrates the uncoupled observation scheme of
Section~\ref{sec:uncoupled}. For each simulated sample, we discarded the
customer identities at departure and recomputed $H_0,H_1,H_2$ using only
the first departure following an arrival that finds the network empty.
The resulting empirical matrices were identical to those obtained from
the matched records in every replication and at every sample size. Thus, for isolated customers, the missing arrival--departure
matching is recovered automatically.

\subsection{A tandem without feedback}

We next illustrate genuine nonidentifiability. Consider a two-node tandem
with external arrival rate $\lambda=0.3$. We compare the two networks with
service-rate vectors $(0.6,1.5)$ and $(1.5,0.6)$. As shown in
Section~\ref{sec:examples-identification}, these ordered parameter vectors are
observationally equivalent, whereas the unordered pair of service rates is
identifiable from the stationary distribution of the total population.

For each replication we estimate $\pi_0$ and $\pi_1$, recover the two loads,
and convert them into an unordered pair of service rates.
Table~\ref{tab:num-tandem} shows the results for $N=20\,000$. The two
experiments yield essentially the same estimates, irrespective of the order of
the servers. 

\begin{center}
\begin{minipage}[t]{0.88\textwidth}
\vspace{0pt}
\centering
\setlength{\tabcolsep}{7pt}
\begin{tabular}{c|cc}
\hline
true ordered rates & smaller estimate & larger estimate\\
\hline
$(0.6,1.5)$ & 0.602 (0.018) & 1.512 (0.171)\\
$(1.5,0.6)$ & 0.602 (0.018) & 1.508 (0.165)\\
\hline
\end{tabular}
\captionof{table}{Estimated unordered service rates at $N=20\,000$. Monte
Carlo mean with standard deviation in parentheses. \vspace{2mm}}
\label{tab:num-tandem}
\end{minipage}
\end{center}

Thus the simulation reflects exactly the distinction in the theory: the data
reveal which two service rates are present, but not which rate belongs to which
position in the tandem.

\subsection{A tandem with feedback}

Next, consider the feedback tandem of
Section~\ref{sec:examples-identification}. We fix $p_{21}=0.4$
(so that $q=0.6$), take $\mu_1=1$ and $\mu_2=0.8$, and vary
the external arrival rate $\lambda$. For each value of
$\lambda$ we use $500$ independent replications with $N=20\,000$. The
stationary population distribution first determines $\rho_1+\rho_2$ and
$\rho_1\rho_2$, after which $q$ is estimated from the isolated-customer
probability $h$ through
\[
\widehat q
=
\frac{\widehat h^{-1}-1-(\widehat\rho_1+\widehat\rho_2)}
{\widehat\rho_1\widehat\rho_2}.
\]

Table~\ref{tab:num-feedback} shows that the estimator remains centered close
to the true value $q=0.6$ throughout the range considered. Its precision is
best at an intermediate load. At high load, arrivals finding the network empty
become rare. At very low load, a different effect appears: conditional on the
loads, the sensitivity of
$h=1/(1+\rho_1+\rho_2+q\rho_1\rho_2)$ to $q$ is proportional to
$\rho_1\rho_2$, which is then small. 

\begin{center}\vspace{2mm}
\begin{minipage}{0.88\textwidth}
\centering
\setlength{\tabcolsep}{6pt}
\begin{tabular}{c|c|r|c|c}
\hline
$\lambda$ & $\pi_0$ & mean no. empty arrivals & mean (sd) of $\widehat q$ & RSD\\
\hline
0.10 & 0.660 & 13,190 & 0.602 (0.115) & 19.1\%\\
0.20 & 0.389 &  7,780 & 0.600 (0.091) & 15.2\%\\
0.30 & 0.188 &  3,757 & 0.602 (0.099) & 16.5\%\\
0.40 & 0.056 &  1,111 & 0.614 (0.168) & 27.3\%\\
\hline
\end{tabular}
\captionof{table}{Estimation of $q$ in the feedback tandem. The RSD is the Monte Carlo
standard deviation divided by the Monte Carlo mean. \vspace{2mm}}
\label{tab:num-feedback}
\end{minipage}
\end{center}

\subsection{Recovering hidden network dimension}

We end with a different use of the end-to-end records. Consider a three-stage
tandem with external arrival rate $\lambda=0.3$, illustrating the ideas of Section \ref{sec:unknown-d}. Every customer enters at the
first stage, visits the second and third stages in sequence, and then leaves the
network. We take $\mu_1=0.75$, $\mu_2=0.50$, and $\mu_3=0.375$, giving loads
$0.4$, $0.6$, and $0.8$.

\begin{center}
\vspace{2mm}
\begin{minipage}{0.88\textwidth}
\centering
\begin{tabular}{c|cccc}
\hline
 & $\sigma_1$ & $\sigma_2$ & $\sigma_3$ & $\sigma_4$\\
\hline
theoretical       & 8.123 & 1.098 & 0.022 & 0\\
$N=20\,000$       & 8.120 & 1.110 & 0.068 & 0.024\\
$N=100\,000$      & 8.115 & 1.101 & 0.036 & 0.015\\
$N=1\,000\,000$   & 8.122 & 1.096 & 0.023 & 0.004\\
\hline
\end{tabular}
\captionof{table}{Singular values of $\mathcal H_4$. The theoretical
values are computed from the true model parameters; empirical entries
are medians over $100$ replications.\vspace{2mm}}
\label{tab:num-dimension}
\end{minipage}
\end{center}

Here the entry mark is constant and the exit mark is constant, so the
boundary marks themselves do not reveal how many service stages lie
inside the network. The labels $1,2,3$ are merely used to describe
the simulated tandem; neither the number of nodes nor the tandem
structure is supplied to the statistician. The arrival and departure
times, however, allow the total population process $M$ to be
reconstructed. By product form, its stationary distribution is that
of the sum of three independent geometric random variables with
parameters $0.4$, $0.6$, and $0.8$.

Following the procedure proposed in Section~\ref{sec:unknown-d}, we form the $4\times4$ Hankel matrix
$\mathcal H_4$ from the normalized stationary probabilities $h_k$. Its
theoretical rank is three. Table~\ref{tab:num-dimension} shows the corresponding
singular values together with their empirical counterparts. As $N$ increases,
the third singular value approaches its positive theoretical value, while the
fourth decreases toward zero. Thus the total-population process reveals a third
service stage that is invisible from the boundary marks alone. The fourth
singular value is not exactly zero in finite samples, even though its
theoretical value is zero. Thus, estimating the number of nodes requires
deciding which small singular values should be treated as zero.

\section{Concluding remarks}
\label{sec:conclusion}We have studied how much of an open single-server Jackson network can
be recovered from passive end-to-end observations. Under transparent
conditions, the external arrival rates, routing probabilities, and
service rates admit an explicit reconstruction from matched customer
records, yielding a simple estimator for which we established
asymptotic normality.

These conditions provide a particularly simple route to
identifiability rather than its boundary. By exploiting the total
population process and, in particular, customers that traverse the
network in isolation, we obtain additional identification results.
A rank condition allows full identifiability even when immediate
departure from some nodes is impossible. For every fixed open routing
matrix without self-transitions, this condition holds for almost
every vector of service rates. A further graph-based condition
guarantees full rank for all admissible parameter values on graphs
satisfying the condition. By time reversal, a dual genericity result
allows some nodes to receive no external arrivals. Thus weaker
assumptions can be traded against a more selective, and potentially
less statistically efficient, use of the data.

Full identifiability cannot always be expected: as illustrated by
the tandem examples, distinct networks may generate the same
end-to-end observations. The stationary distribution of the total
population nevertheless identifies the number of positively loaded
nodes and their unordered loads.

The latter identification methods also apply to a weaker observation
scheme. Even when arrivals and departures are recorded separately,
the total population remains reconstructible and an isolated passage
reveals its own matching. Hence substantial identifiability may persist
without customer-level matching of arrival and departure records.

\medskip 

Many questions remain open. The estimators based on
isolated-customer observations invite a more detailed large-sample
analysis, including their asymptotic distributions and a comparison of
their statistical efficiency with the full-sample estimator. The
model-order procedure suggested for an unknown number of nodes also
calls for a formal consistency analysis. More broadly, it would be
interesting to determine how far these ideas extend beyond Jackson
networks, for example to networks with more general service mechanisms
or without product form.

\clearpage
{
\renewcommand{\bibliofont}{\fontsize{9.5}{10.5}\selectfont}
}
\end{document}